\pdfoutput=1
\documentclass{article}

\usepackage{PRIMEarxiv}

\usepackage[utf8]{inputenc} %
\usepackage[T1]{fontenc} %

\usepackage[symbol*,perpage]{footmisc}
\DefineFNsymbolsTM{daggerfirst}{%
  \textdagger    \dagger
  \textdaggerdbl \ddagger
  \textsection   \mathsection
  \textbardbl    \|%
  \textparagraph \mathparagraph
  {\textdagger\textdagger}       {\dagger\dagger}%
  {\textdaggerdbl\textdaggerdbl} {\ddagger\ddagger}%
  {\textsection\textsection}     {\mathsection\mathsection}%
}
\setfnsymbol{daggerfirst}

\usepackage{hyperref} %
\usepackage{url} %
\usepackage{booktabs} %
\usepackage{amsfonts} %
\usepackage{amsthm}
\usepackage{nicefrac} %
\usepackage{microtype} %
\usepackage{fancyhdr} %
\usepackage{graphicx} %
\graphicspath{{figure/}}
\usepackage{xcolor}
\usepackage{mathtools}
\usepackage{bm}
\usepackage{subcaption}
\usepackage[square,numbers]{natbib}
\usepackage{doi}

\usepackage{soul}
\usepackage{tikz}
\usetikzlibrary{positioning, fit, calc, decorations.pathreplacing, shapes.geometric, arrows.meta, backgrounds}

\pgfdeclarelayer{background}
\pgfdeclarelayer{foreground}
\pgfsetlayers{background,main,foreground}

\usepackage{circuitikz}
\usepackage{xurl}
\usepackage{amssymb}
\usepackage{multirow}
\usepackage{kotex}

\usepackage{pifont}

\usepackage[acronym]{glossaries}
\newacronym{cr3bp}{CR3BP}{Circular Restricted Three-Body Problem}
\newacronym{pcr3bp}{PCR3BP}{Planar Circular Restricted Three-Body Problem}
\newacronym{er3bp}{ER3BP}{Elliptic Restricted Three-Body Problem}
\newacronym{per3bp}{PER3BP}{Planar Elliptic Restricted Three-Body Problem}
\newacronym{bcr4bp}{BCR4BP}{Bi-Circular Restricted Four-Body Problem}
\newacronym{hr4bp}{HR4BP}{Hill Restricted Four-Body Problem}
\newacronym{qbcp}{QBCP}{Quasi Bi-Circular Problem}
\newacronym{qhr4bps}{QHR4BPs}{Quasi-Hill Restricted Four-Body Problems}
\newacronym{hfem}{HFEM}{Higher-Fidelity Ephemeris Model}
\newacronym{qpo}{QPO}{Quasi-Periodic Orbit}
\newacronym{qpos}{QPOs}{Quasi-Periodic Orbits}
\newacronym{kam}{KAM}{Kolmogorov-Arnold-Moser}
\newacronym{po}{PO}{Periodic Orbit}
\newacronym{pos}{POs}{Periodic Orbits}
\newacronym{pd}{PD}{period-doubling}
\newacronym{dro}{DRO}{Distant Retrograde Orbit}
\newacronym{dros}{DROs}{Distant Retrograde Orbits}
\newacronym{laskar}{L-NAFF}{Laskar-Numerical Analysis of Fundamental Frequency}

\glsdisablehyper

\definecolor{cf}{rgb}{1,0,1}

\definecolor{southern}{rgb}{0.00, 1.00, 1.00}

\tikzset{
    markerbase/.style={
        regular polygon,
        regular polygon sides=3,
        draw=black,
        line width=0.4pt,
        inner sep=0pt,
        minimum size=1.0em, %
        baseline=-0.3ex
    }
}

\usepackage{colortbl}

\newcommand{\markscale}{1.0}
\newcommand{\foldmark}{\raisebox{-0.2ex}{\includegraphics[scale=\markscale]{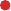}}}
\newcommand{\nofoldmark}{\raisebox{-0.2ex}{\includegraphics[scale=\markscale]{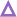}}}
\newcommand{\starmark}{\raisebox{-0.2ex}{\includegraphics[scale=\markscale]{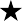}}}

\tikzset{branchmark/.style={draw=black, line width=0.4pt, fill=black!40, inner sep=0pt,
                            minimum size=0.62em}}
\newcommand{\origmark}{\tikz[baseline=-0.35ex]{\node[branchmark, diamond, aspect=1]{};}}
\newcommand{\foldedmark}{\tikz[baseline=-0.35ex]{\node[branchmark, rectangle]{};}}
\newcommand{\secondarymark}{\tikz[baseline=-0.35ex]{\node[branchmark, regular polygon,
                            regular polygon sides=3, minimum size=0.72em]{};}}
\newcommand{\inlinemarkscale}{1.0}
\newcommand{\resmark}{\raisebox{-0.2ex}{\includegraphics[scale=\inlinemarkscale]{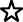}}}

\definecolor{pdbrown}{HTML}{8C564B}
\newcommand{\pdmark}{\tikz[baseline=-0.35ex]{\node[branchmark, diamond, aspect=1,
                     fill=pdbrown, draw=pdbrown]{};}}

\usepackage{enumitem}

\title{\Large{Normal-Internal Resonance Gaps \\ in a Periodically Forced Three-Body Problem}}

\author{
  Beom Park\\
  Apollo 11 Postdoctoral Fellow \\
  School of Aeronautics and Astronautics \\
  Purdue University \\
  West Lafayette, IN, USA, 47907 \\
  \texttt{park1103@purdue.edu} \\
  \And
  Kathleen C. Howell \\
  Hsu Lo Distinguished Professor \\
  School of Aeronautics and Astronautics \\
  Purdue University \\
  West Lafayette, IN, USA, 47907 \\
  \texttt{howell@purdue.edu}
}
\begin{document}
\maketitle

\begin{abstract}

The persistence of invariant tori under perturbation is generally not guaranteed at commensurabilities between the frequencies of the tori and those of the perturbation. The current analysis traces this resonant behavior in a periodically forced extension of the \acrfull{cr3bp}, i.e., the \acrfull{er3bp}, within the Earth-Moon system. The mechanism is a normal-internal resonance, a commensurability between the normal (center-mode) frequency of a \acrshort{cr3bp} periodic orbit and its orbital and forcing frequencies. The order of the resonance fixes the bifurcation induced, resulting in gaps along families of periodic orbits under the perturbation. A first-order resonance supplies a fold bifurcation that annihilates the counterpart continued from the \acrshort{cr3bp} orbit and opens an existence gap in the family, whereas a second-order resonance induces a period-doubling bifurcation that destabilizes the orbit without destroying it (stability gap). The mechanism is demonstrated in detail along the \acrfull{dro} family. A combination of continuation and grid searches reveals gaps at several normal-internal resonance locations where the surrounding bounded motion is strongly depleted. The L$_2$ halo orbit family serves as an extended case study, where two center modes open two independent resonance channels, consistent with the previously documented gaps in the literature. The normal-internal resonance, thus, plays an important role in the structural evolution of \acrshort{cr3bp} periodic orbits into their perturbed analogs; the mechanism is expected to generalize to other orbital families with a center mode as well as to other types of perturbation.

\end{abstract}

\section{Introduction}
\label{sec:intro}

Invariant tori form the skeleton that organizes the phase space for a Hamiltonian system, and an important question concerns their evolution once the system is perturbed. When the perturbation is conservative and (quasi-)periodic in time, the classical answer is supplied through a persistence theorem of \acrfull{kam} type; a nonresonant invariant torus survives a sufficiently small forcing amplitude, acquiring the forcing frequencies as additional dimensions~\cite{jorba1997persistence}. The resonances that such theorems exclude, however, are precisely where the perturbation acts most strongly. One such case is organized by a \emph{normal-internal} resonance, in the sense of \citet{broer2003normal}: a commensurability between the normal frequency of the original torus (the frequency of its center mode) and the internal orbital and perturbing frequencies. Then, the \emph{order} of the resonance, i.e., the integer multiplying the normal frequency, predicts the type of bifurcation that reorganizes the original invariant tori and their surrounding phase space. Saddle-node and period-doubling bifurcations arise at the two lowest orders, resulting in resonance ``gaps'' in the phase space \cite{broer2003normal}.

A concrete and practically consequential realization of the normal-internal resonance is the three-body problem within the context of the Earth-Moon system. With the Earth-Moon \acrfull{cr3bp} assumed as an unperturbed, autonomous Hamiltonian system with families of invariant tori, a \acrfull{hfem} may be envisioned as a quasi-periodically perturbed extension of the \acrshort{cr3bp}~\cite{gomez2002solar}. Viewed in this manner, the normal-internal resonance mechanism is one of the routes that structurally alter the \acrshort{cr3bp} tori on the way to realistic dynamics. Since a \acrshort{hfem} departs from the \acrshort{cr3bp} model in several respects at once, a systematic breakdown of the perturbing accelerations aids the characterization of that departure. Various perturbations, e.g., the solar gravity and the Earth-Moon pulsation ($\approx$ eccentricity), may be selectively included in periodic forms to gauge their influence on the tori~\cite{park2024assessment}. Characterizing the survival and evolution of the tori within such a controlled environment then informs the realistic dynamical environment in general~\cite{peterson2024dynamics} and supplies enhanced initial guesses for the numerical construction of analog solutions suitable for spaceflight~\cite{park2025frequencyhierarchy, brown2026orbit}. The current investigation focuses on one of the periodic extensions of the \acrshort{cr3bp}, the \acrfull{er3bp}. The model introduces the changing distance between the Earth and Moon through their mutual orbital eccentricity; the \acrshort{er3bp} is selected because the eccentricity is a principal driver of the geometric departure from the \acrshort{cr3bp} for many periodic orbits in the vicinity of the L$_{1,2}$ libration points and the Moon~\cite{park2024assessment, park2025numerical}.

Multiple investigations document the challenging behaviors of particular Earth-Moon orbital structures from the \acrshort{cr3bp} in transition to higher-fidelity dynamics. \citet{davis2017stationkeeping} report that subsets of L$_{1,2}$ halo orbits in the Earth-Moon system demonstrate severe geometry shifts from the \acrshort{cr3bp} to a \acrshort{hfem}. \citet{park2025characterization} attribute the shifts to a lack of bounded solutions within the \acrshort{hfem}, examined through the \acrshort{er3bp}. The reported geometric deviations along the L$_2$ halo family correlate strongly with saddle-node bifurcations in the \acrshort{er3bp}. Upon evolution beyond such a bifurcation, the continuation recovers no suitable analog within the \acrshort{er3bp}, and long-term bounded solutions become correspondingly difficult to locate within the \acrshort{hfem}. While \citet{park2025characterization} numerically examine where the saddle-node bifurcations occur along a single family, i.e., the L$_2$ halos, the underlying cause remains largely open.

The current analysis furthers the understanding of bifurcations within the \acrshort{er3bp}~\cite{park2025characterization} through the lens of the normal-internal resonance~\cite{broer2003normal}. The framework, originally established for quasi-periodically forced oscillators~\cite{broer2003normal}, is applied here within the context of the \acrshort{er3bp}. The analysis proceeds along the continuation process as the \acrshort{cr3bp} \acrfull{pos} evolve into their counterparts within the \acrshort{er3bp}, complemented by numerical propagations over grids of initial conditions that expose the surrounding phase space. The resonance condition couples the normal frequency to the orbital and forcing frequencies, and the \emph{order} of the resonance fixes the type of bifurcation that the resonant member orbit undergoes. Each such bifurcation occurs not at a single orbit but over an interval of neighboring family members, and this interval constitutes a resonance \emph{gap}: at order one, a fold bifurcation annihilates the counterpart continued from the \acrshort{cr3bp} \acrshort{po}, rendering a gap in existence; at order two, a period-doubling bifurcation leaves the counterpart intact but normally hyperbolic, rendering a gap in stability. Along the \acrfull{dro} family, the mechanism is traced in detail through bifurcation analysis and a grid search, illustrating the gaps at several normal-internal resonance locations. The L$_2$ halo orbit family serves as another sample case study; the previously reported challenging transition behaviors \cite{davis2017stationkeeping,park2025characterization} are consistent with the same resonance mechanism. Altogether, the proposed direction generalizes to other orbital structures and to other types of perturbation, ultimately aiding the understanding of the Earth-Moon dynamical environment as the \acrshort{cr3bp} structures evolve under realistic dynamics.

The current analysis is organized as follows. A review of the \acrshort{cr3bp} and its \acrshort{er3bp} extension comprises Section~\ref{sec:background}, including the continuation of orbit families into the forced model and the center-mode frequency. In Section~\ref{sec:framework}, the normal-internal resonance framework is developed: the resonance condition, the fold and period-doubling bifurcations it induces, and the resulting resonance gap along a family of \acrshort{pos}. The \acrshort{dro} family is introduced in Section~\ref{sec:dro} as the primary example. The reinterpretation of the documented L$_2$ halo gaps through the same mechanism is the focus of Section~\ref{sec:halo}. The generality of the mechanism and the implications comprise Section~\ref{sec:discussion}, and concluding remarks are offered in Section~\ref{sec:conclusions}.

\section{Background}
\label{sec:background}

In this section, the dynamical background is assembled for the remainder of the paper. The two dynamical models are introduced first: the \acrshort{cr3bp} (Sec.~\ref{sec:cr3bp}) and one of its periodically forced extensions, the \acrshort{er3bp} (Sec.~\ref{sec:er3bp}). The \acrshort{po} families in the \acrshort{cr3bp} and their evolution into the \acrshort{er3bp} are then described (Sec.~\ref{sec:continuation}). Lastly, the center-mode frequency is defined across the two dynamical models (Sec.~\ref{sec:center_manifold}).

\subsection{\texorpdfstring{\acrfull{cr3bp}}{Circular Restricted Three-Body Problem (CR3BP)}}
\label{sec:cr3bp}

The \acrshort{cr3bp} dynamics are briefly reviewed within the context of the Earth-Moon system. The model assumes a circular motion for two celestial bodies (primaries, i.e., the Earth and Moon) and describes the motion of a small body under the gravitational influence from the primaries. The models in the current investigation adopt a rotating frame with unit vectors defined as: $\hat{\bm{x}}$ is directed from the Earth to the Moon, $\hat{\bm{z}}$ coincides with the angular momentum vector for the primary motions, and $\hat{\bm{y}}$ completes a dextral triad. The center of the frame is located at the barycenter of primaries. The characteristic length is defined as the (constant) Earth-Moon distance, $l_*$. The characteristic time is defined as $t_* = \sqrt{\frac{l_*^3}{\tilde{\mu}_*}}$ with $\tilde{\mu}_*$ being the sum of the dimensional gravitational parameters of Earth and Moon. Then, dimensional length and time are nondimensionalized by $l_*$ and $t_*$, respectively. The mass ratio is defined as $\mu = \tilde{\mu}_M/\tilde{\mu}_*$, where $\tilde{\mu}_M$ is the gravitational parameter for the Moon. The spacecraft position in the rotating frame is denoted as $\vec{\rho} = x\hat{\bm{x}} + y\hat{\bm{y}} + z\hat{\bm{z}}$. The nondimensional time, $t$, serves as the independent variable in the \acrshort{cr3bp}, where the overdot denotes differentiation with respect to $t$, i.e., $\dot{(\cdot)}= \mathrm{d}(\cdot)/\mathrm{d}t$. Then, the equations of motion for the third, infinitesimally small, body render \cite{szebehely2012theory},
\begin{align}
    \label{eq:eom_cr3bp}
    \ddot{\vec{\rho}} = -2\hat{\bm{z}} \times \dot{\vec{\rho}} + \nabla \Omega_C,
\end{align}
where $\Omega_C = \tfrac{1}{2}\left(x^2 + y^2\right) + \dfrac{1-\mu}{r_1} + \dfrac{\mu}{r_2}$ is the pseudo-potential function, with $r_1 = \sqrt{(x+\mu)^2 + y^2 + z^2}$ and $r_2 = \sqrt{(x-1+\mu)^2 + y^2 + z^2}$ denoting the spacecraft distances to the Earth and the Moon, respectively. When $z = \dot{z} = 0$, the \acrshort{cr3bp} reduces to the \acrfull{pcr3bp}.

\subsection{\texorpdfstring{\acrfull{er3bp}}{Elliptic Restricted Three-Body Problem (ER3BP)}: a Periodically Forced Model}
\label{sec:er3bp}

The \acrshort{er3bp} is an extension of the \acrshort{cr3bp} where the motion of the primaries is now more generally represented as an ellipse rather than a circle. While the dimensional distance between the primaries pulsates along the evolution of the true anomaly, $f$, the rotating frame adopts an adaptive normalization where unity within the frame corresponds to the instantaneous Earth-Moon distance. Within this ``pulsating-rotating'' frame, with the true anomaly $f$ as the independent variable ($(\cdot)' \equiv \mathrm{d}(\cdot)/\mathrm{d}f$), the equations of motion yield \cite{szebehely2012theory},
\begin{align}
  \label{eq:eom_er3bp}
  \vec{\rho}\,'' = -2\hat{\bm{z}} \times \vec{\rho}\,' + \nabla \Omega_E,
\end{align}
where the pseudo-potential is $\Omega_E = \dfrac{1}{1 + e\cos f}\,\Omega_C - \dfrac{e\cos f}{1 + e\cos f}\cdot\dfrac{z^2}{2}$. Note, the \acrshort{er3bp} dynamics reduce to the \acrshort{cr3bp} at $e = 0$ where $f$ then coincides with $t$. For the Earth-Moon system, the value $e = 0.055$ is representative \cite{park2024assessment} and is adopted in the current work. The \acrshort{er3bp} is a periodically forced model within the pulsating-rotating frame with $\nu_E =1$ as its frequency, measured in $f$. Similarly to the \acrshort{pcr3bp}, the planar restriction renders the \acrfull{per3bp}.

\subsection{Evolution of the \texorpdfstring{\acrshort{cr3bp}}{CR3BP} Periodic Orbit Families into the \texorpdfstring{\acrshort{er3bp}}{ER3BP} Analogs}
\label{sec:continuation}

The \acrshort{cr3bp}, being a time-autonomous Hamiltonian system, supplies \acrshort{pos} in smooth one-parameter families (generically, away from bifurcations) parametrized by its integral of motion~\cite{henon1997generating,meyer2017introduction}. A sample structure, the \acrfull{dro} family, is illustrated in Fig.~\ref{fig:cr3bp_family_overview}. The \acrshort{dros} are retrograde orbits around the Moon within the rotating frame. The family depicted in Fig.~\ref{fig:cr3bp_family_overview} is colored by the orbital period, demonstrating a monotonic growth in period as the orbits expand within the position space. Denoting the period as $P$, the orbital frequency associated with $P$ is defined as $\nu_P = 2\pi/P$.

\begin{figure}[htbp]
  \centering
  \includegraphics[width=0.6\linewidth]{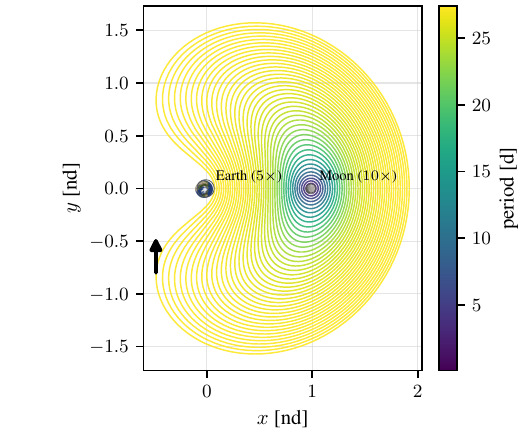}
  \caption{The \acrshort{dro} family in the Earth-Moon \acrshort{cr3bp}, rotating-frame $x$-$y$
  projection, colored by orbital period.}
  \label{fig:cr3bp_family_overview}
\end{figure}

Within the \acrshort{er3bp}, the dynamics are now time-dependent with $\nu_E = 1$ as the system frequency, and the \acrshort{cr3bp} \acrshort{pos} evolve distinctly depending on the resonance between $\nu_P$ and $\nu_E$. Resonance occurs when $\nu_P/\nu_E = p/q$ for a pair of coprime positive integers $p,q$; the orbital structure then completes $p$ revolutions in the rotating frame while the primaries' elliptic motion completes $q$ cycles. For a sufficiently small $e$, the resulting \acrshort{po} counterparts persist as subharmonic \acrshort{pos}, whose existence and bifurcations follow from a subharmonic Melnikov analysis~\cite{yagasaki1996subharmonic}\footnote{The continuable forcing phases, e.g., the true anomaly for the \acrshort{er3bp} at a fixed location along the orbit, are selected by the simple zeros of the associated Melnikov function. Within the context of the \acrshort{cr3bp} and its periodic extensions, such a technique is demonstrated for the \acrfull{hr4bp}~\cite{brown2025structure}, a related problem to the \acrshort{er3bp} that mainly introduces solar gravity rather than the Earth-Moon pulsation.}. When $\nu_P$ and $\nu_E$ are incommensurate (Diophantine), the analog persists as a two-dimensional (2D) \acrfull{qpo}: the original \acrshort{po}, a one-dimensional (1D) torus, acquires the forcing frequency and persists as a 2D torus~\cite{jorba1997persistence}. Existence guarantees for both types, i.e., subharmonic \acrshort{pos} and 2D \acrshort{qpos}, are rigorous only in the small-forcing ($e\ll 1$) regime; for the realistic value $e = 0.055$ under investigation, existence is not assured theoretically and is typically established a posteriori through numerical continuation.

A \acrshort{cr3bp} \acrshort{po} belongs to a one-parameter family, and introducing the \acrshort{er3bp} perturbation $e$ extends each member along a second, independent dimension. The orbital families examined in the current investigation evolve monotonically in $\nu_P$; a counterpart is therefore located within the resulting 2D domain by the pair $(\nu_P, e)$. In practice, 1D numerical continuations are employed to map out this domain, following the strategy demonstrated for the L$_2$ halo family in \citet{park2025characterization}. The current analysis fixes $P$, or equivalently $\nu_P$. Then, originating from the seed for each \acrshort{cr3bp} \acrshort{po}, continuation over $0\le e\le0.055$ carries the dynamics from the \acrshort{cr3bp} ($e=0$) to the \acrshort{er3bp} ($e=0.055$), resulting in counterparts at the target dynamics. This continuation direction offers two benefits. First, as $\nu_E\equiv1$, fixing $\nu_P$ fixes the resonance ratio $\nu_P/\nu_E$ and, hence, the type of object being continued (a \acrshort{po} when $\nu_P/\nu_E$ is rational, a \acrshort{qpo} otherwise) and its numerical corrections constraints along the entire branch of continuation\footnote{In contrast, a continuation process that fixes $e$ and varies $\nu_P$ does not generally yield a continuous family. Quasi-periodic tori persist only for $\nu_P$ satisfying a Diophantine condition, so the branch is defined only on a Cantor-like set whose omitted intervals lie in the vicinity of the $p{:}q$ rational ratios. At these ratios, the corrector must instead impose periodicity.}. Second, continuing in $e$ further yields an informative diagnostic. The continued branches collectively trace the existence ``boundary'' for each counterpart, the numerically detectable line in $e$ where the structure ceases to continue \cite{park2025characterization}. For these reasons, the current work adopts $e$ as the continuation parameter with $\nu_P$ held fixed along each one-parameter family. The continuation is implemented for $e \ge 0$ only. Negative eccentricity does not constitute a distinct regime; replacing $e$ by $-e$ is equivalent to shifting the forcing phase by $\pi$, i.e.\ $f \mapsto f + \pi$ (Eq.~\eqref{eq:eom_er3bp}), such that a branch continued to $e < 0$ reproduces one already produced at $|e|$, up to this phase shift. Throughout the current investigation, $\nu_P$ denotes a frequency measured in the true anomaly $f$, the independent variable of the \acrshort{er3bp}. For simplicity, $\nu_P$ is also reported through its originating \acrshort{cr3bp} period\footnote{Along a fixed $\nu_P$ continuation, $e > 0$ implies a shift in the dimensional period as the conversion between $f$ and $t$ relies on $e$~\cite{sanaga2025unified}.} in days (d), $P = (2\pi/\nu_P)\,t_*/86400$~d.

The \acrshort{cr3bp} \acrshort{pos} under investigation are symmetric with respect to the $xz$-plane and generally admit two subharmonic \acrshort{po} counterparts within the \acrshort{er3bp} for each resonance ratio $p{:}q$; both of these counterparts retain the same $xz$-plane symmetry in the \acrshort{er3bp}. The two counterparts are distinguished by the pairing of (1) the orbital apsides orientation with respect to the Moon on the $x$-axis, i.e., $x < 1-\mu$ (``left'' of the Moon) and $x > 1-\mu$ (``right'' of the Moon), with (2) the primaries' apsides, i.e., the Moon at perigee or apogee, corresponding to $f=0$ and $f=\pi$, respectively~\cite{peng2015stability, ferrari2018periodic}. For the resonance ratio $p{:}q$ with an even $p$, both primaries' apsides ($f = 0$ and $f = \pi$) occur at the left orbital apsides $x<1-\mu$ (counterpart `A') or right orbital apsides $x>1-\mu$ (counterpart `B'); with an odd $p$ and an odd $q$, $f=0$ at $x<1-\mu$ and $f=\pi$ at $x>1-\mu$ (counterpart `A') or $f=0$ at $x>1-\mu$ and $f=\pi$ at $x<1-\mu$ (counterpart `B'); with an odd $p$ and an even $q$, both orbital apsides occur at $f=0$ (counterpart `A') or at $f=\pi$ (counterpart `B'). As such, two \acrshort{po} counterparts exist for each resonance ratio, distinguished by combinations of the orbital and primaries' apsides following the parities of $p$ and $q$. In contrast, when $\nu_P$ and $\nu_E$ are incommensurate, the counterpart collapses to a single 2D \acrshort{qpo}. The continuation procedure accordingly traces one-parameter branches for two counterparts in the resonant case and one in the incommensurate case.

The numerical corrections procedure employed for the continuation is briefly reviewed, following the authors' prior work~\cite{park2025characterization}. With a \acrshort{cr3bp} \acrshort{po} at $e=0$ as the initial seed, the corrector enforces a periodicity constraint over the total period $2p\pi/\nu_P = 2q\pi/\nu_E$ for a resonant subharmonic \acrshort{po}. For the $xz$-plane symmetric \acrshort{pos} under investigation, the corrector refines the initial condition at an orbital apse, i.e., $y = x' = z' = 0$ initiated with an apsidal primary configuration ($f = 0$ or $ f = \pi$), that satisfies another orbital apse at the half period of the \acrshort{po}, i.e., after $p \pi /\nu_P$. For incommensurate frequencies $\nu_P, \nu_E$, the numerical process locates an invariant curve of the 2D \acrshort{qpo}, leveraging the approaches devised by \citet{gomez2001dynamics2} as well as \citet{olikara2012numerical}. A stroboscopic map with period $P$ reduces the dimension of 2D \acrshort{qpo} to a 1D invariant curve, parameterized by the true anomaly $f$ of the forcing accelerations. A differential corrector then locates the Fourier coefficients that approximate this curve. While this curve may be constructed at any location along the orbit, the current investigation adopts a location where the average value of $y$ along the curve is zero. This selection guides the invariant curve to a location near the orbital apsides from the original \acrshort{cr3bp} \acrshort{po} and facilitates comparison with the subharmonic \acrshort{po} counterparts that leverage these symmetric configurations. For both types of counterparts, i.e., subharmonic \acrshort{pos} and 2D \acrshort{qpos}, the continuation then advances at incremental steps in $e$, tracing the tangent to each one-parameter \acrshort{er3bp} family. Refer to \citet{park2025characterization} for further details on the numerical continuation procedure.

In many cases, the one-parameter branches of structures display monotonic growth in $e$ until they reach the target value, $e = 0.055$, identifying the analog solutions within the target \acrshort{er3bp} dynamics. In Fig.~\ref{fig:er3bp_52_continuation}, this monotonic behavior is displayed within the \acrshort{dro} family for the $p{:}q = 5{:}2$ \acrshort{po} (both counterparts) and a nearby \acrshort{qpo}. The horizontal axis is the initial $x$ value ($x_0$) constructed at the left orbital apse ($x < 1-\mu$), and the vertical axis is the eccentricity $e$. As $p = 5$ is odd, the two \acrshort{po} counterparts are distinguished by the initial $f$ values at the orbital apse located at $x < 1-\mu$: counterpart `A' ($f = 0$, solid in Fig.~\ref{fig:er3bp_52_continuation}) and counterpart `B' ($f = \pi$, dashed in Fig.~\ref{fig:er3bp_52_continuation}). The total period for the subharmonic \acrshort{po} is $5P = 4\pi$, resulting in $P \approx 10.93$~d. A nearby \acrshort{qpo} is depicted in gray within Fig.~\ref{fig:er3bp_52_continuation} at a nearby period of $P\approx 10.90$~d; for the \acrshort{qpo}, $x_0$ is evaluated at true anomalies $f = 0$ and $f = \pi$ along the invariant curve located where an average $y$ value is $0$, to the left of the Moon. The orbital geometries for the \acrshort{pos} are plotted in Fig.~\ref{fig:er3bp_po_counterparts}. The nearby \acrshort{qpo} is depicted in Fig.~\ref{fig:er3bp_qpo}; over many revolutions its trajectory densely fills a band in the position space (gray). A single highlighted trajectory spanning eight revolutions ($8P$) is displayed. For both the continuation behavior (Fig.~\ref{fig:er3bp_52_continuation}) and the resulting orbital geometry (Figs.~\ref{fig:er3bp_po_counterparts} and~\ref{fig:er3bp_qpo}), the \acrshort{qpo} closely resembles the neighboring \acrshort{pos}.

\begin{figure}[htbp]
  \centering
  \begin{subfigure}{\textwidth}
    \centering
    \includegraphics[width=\linewidth]{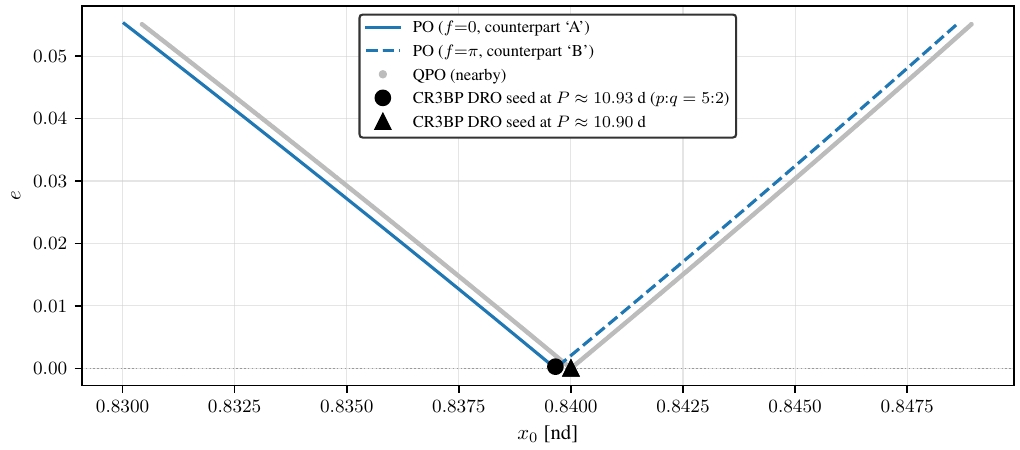}
    \caption{Continuation diagram: eccentricity ($e$) versus initial $x$ value ($x_0$).}
    \label{fig:er3bp_52_continuation}
  \end{subfigure}

  \begin{subfigure}{0.49\textwidth}
    \centering
    \includegraphics[width=\linewidth]{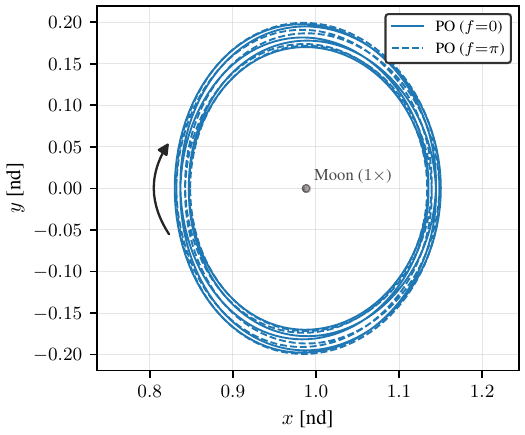}
    \caption{\acrshort{po} geometry at $e=0.055$.}
    \label{fig:er3bp_po_counterparts}
  \end{subfigure}
  \hfill
  \begin{subfigure}{0.49\textwidth}
    \centering
    \includegraphics[width=\linewidth]{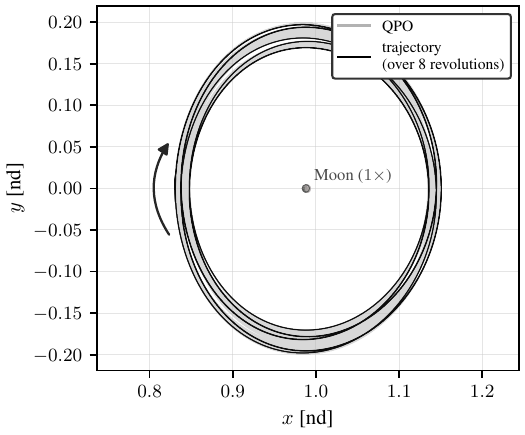}
    \caption{Nearby \acrshort{qpo} geometry at $e = 0.055$.}
    \label{fig:er3bp_qpo}
  \end{subfigure}
  \caption{Sample continuation near $p{:}q = 5{:}2$ resonance from the \acrshort{cr3bp} ($e=0$) into the
  \acrshort{er3bp} ($e=0.055$).}
  \label{fig:er3bp_continuation}
\end{figure}

\subsection{Center-Mode Frequency}
\label{sec:center_manifold}

\subsubsection{\texorpdfstring{\acrshort{cr3bp}}{CR3BP}}

The \acrshort{cr3bp} \acrshort{pos} under investigation are normally elliptic, admitting center-mode frequencies. Such frequencies are examined with the monodromy matrix, constructed over the period of each \acrshort{po}. As the \acrshort{cr3bp} is a Hamiltonian system, the monodromy matrix yields three reciprocal eigenvalue pairs (two for the \acrshort{pcr3bp}). Then, the time-independent nature of the dynamics renders one of the pairs to be unity. Each remaining pair is elliptic (a center mode) when its multipliers lie on the unit circle, i.e., $\lambda=e^{\pm i\psi}$ with $i^2 = -1$, and hyperbolic (a saddle mode) when they are real reciprocals, i.e., $\lambda,1/\lambda\in\mathbb{R}$. Two pairs may additionally undergo a Krein collision and exist as a complex quadruplet, i.e., $\lambda, \bar{\lambda}, 1/\lambda, 1/\bar{\lambda}$ where overbar is a complex conjugate.

\begin{figure}[htbp]
  \centering
  \begin{subfigure}{0.49\textwidth}
    \centering\includegraphics[width=\linewidth]{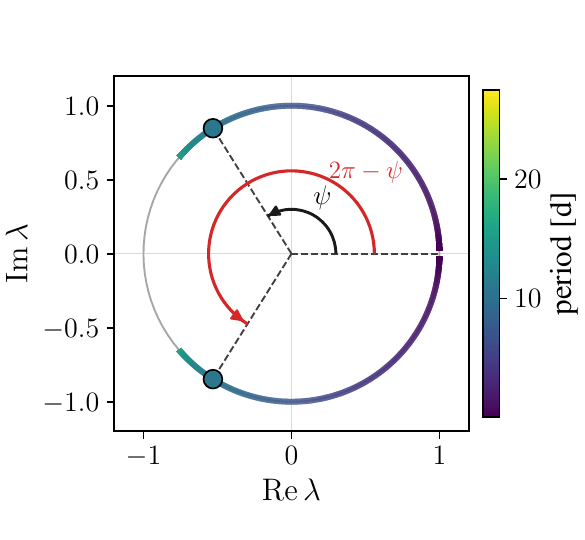}
    \caption{Rising ($\mathrm{d}\Psi/\mathrm{d}P > 0$) branch. The dots indicate the $p{:}q = 5{:}2$ resonance.}\label{fig:dro_eig_psi_a}
  \end{subfigure}\hfill
  \begin{subfigure}{0.49\textwidth}
    \centering\includegraphics[width=\linewidth]{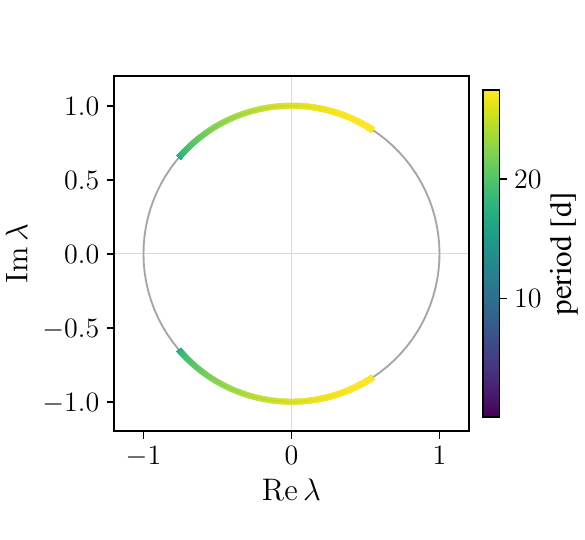}
    \caption{Receding ($\mathrm{d}\Psi/\mathrm{d}P < 0$) branch.}\label{fig:dro_eig_psi_b}
  \end{subfigure}

  \begin{subfigure}{0.62\textwidth}
    \centering\includegraphics[width=\linewidth]{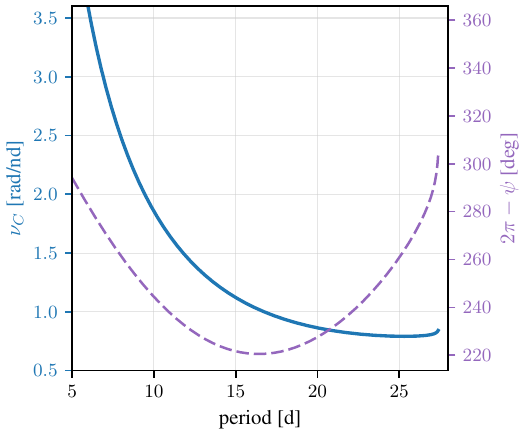}
    \caption{Center-mode frequency ($\nu_C$) and effective winding angle ($\Psi = 2\pi - \psi$) versus orbital period $P$.}\label{fig:dro_family_nuC}
  \end{subfigure}
  \caption{Center eigenvalue pair and frequency for the \acrshort{dro} family within the \acrshort{pcr3bp}.}
  \label{fig:dro_eig_psi}
\end{figure}

The \acrshort{dro} family in Fig.~\ref{fig:cr3bp_family_overview} is analyzed in terms of its elliptic eigenvalue pair within the \acrshort{pcr3bp}. For the range of periods depicted in Fig.~\ref{fig:cr3bp_family_overview}, the \acrshort{dro} admits a center pair; the winding angle $\psi$ demonstrates a nonmonotonic evolution along the family as the period increases. Figures~\ref{fig:dro_eig_psi_a} and~\ref{fig:dro_eig_psi_b} display the rising and receding branches of $\psi$ along the family, respectively, where the center eigenvalue pairs are plotted on the unit circle within the complex plane, colored by the orbital period $P$. Note, the raw winding angle $0 < \psi < \pi$ is measured from $+1$ in the counterclockwise direction, whereas its complement $2\pi -\psi$ measures the long-way sweep. For example, at the resonance ratio $p{:}q = 5{:}2$, the winding angle is $\psi \approx 122^\circ$ ($2\pi - \psi \approx 238^\circ$), where the corresponding eigenvalue pair is marked with circles in Fig.~\ref{fig:dro_eig_psi_a}. The effective winding angle $\Psi$ is defined to be the true winding that solves this ambiguity between $\psi$ and $2\pi-\psi$. The angle is supplied via $\Psi=\pi(1-\kappa)+\kappa\psi$ (i.e.\ $\psi$ if $\kappa=+1$, $2\pi-\psi$ if $\kappa=-1$), where $\kappa$ is the \emph{Krein signature} for the eigenvalue pair. It is determined as $\kappa = \mathrm{sgn}\,\mathrm{Im}\big(\vec{\xi}^{\,\mathsf{H}}\mathbb{J}\vec{\xi}\,\big)$, where the superscript $\mathsf{H}$ is the conjugate transpose and $\mathbb{J} = \left[\begin{smallmatrix} 0 & \mathrm{I} \\ -\mathrm{I} & 0 \end{smallmatrix}\right]$ is the symplectic matrix. Here, $\vec{\xi}$ is the eigenvector of the monodromy matrix associated with $\lambda = e^{+i\psi}$ ($0 < \psi < \pi$), expressed in the canonical coordinates, i.e., the position $\vec{\rho}$ and the momentum $\dot{\vec{\rho}} + \hat{\bm{z}} \times \vec{\rho}$. The signature is constant along the \acrshort{dro} family~\cite{howard1987linear}. Then, the \emph{center-mode frequency} is
\begin{equation}
  \nu_C= \frac{\Psi}{P} =\frac{\Psi}{2\pi}\,\nu_P.
  \label{eq:nuC}
\end{equation}
For the \acrshort{dro} family, $\kappa = -1$; as such, $\Psi = 2\pi - \psi$. This effective winding angle as a function of the period is illustrated in Fig.~\ref{fig:dro_family_nuC} on the right vertical axis. The corresponding center-mode frequency $\nu_C$ is depicted on the left vertical axis. The center-mode frequency is also denoted the \emph{normal frequency}, i.e., normal to the underlying \acrshort{po} within the \acrshort{cr3bp}.

\subsubsection{\texorpdfstring{\acrshort{er3bp}}{ER3BP}}\label{sec:center_er3bp}

The stability information for the \acrshort{cr3bp} \acrshort{pos} evolves as eccentricity is introduced. For illustration, assume a resonance ratio of $p{:}q$ between $\nu_P{:}\nu_E$ that results in subharmonic \acrshort{po} counterparts within the \acrshort{er3bp}; the monodromy matrix is evaluated over the subharmonic period $2q\pi/\nu_E = 2p\pi/\nu_P$. As nonzero eccentricity is introduced, the trivial eigenvalue pair from the \acrshort{cr3bp} \acrshort{po} bifurcates; recalling that two counterparts (`A' and `B') exist, the trivial pair evolves to elliptic and hyperbolic pairs for these two counterparts \cite{peng2015stability,ferrari2018periodic}, an opposite-stability split reminiscent of the Poincar\'e-Birkhoff alternation of elliptic and hyperbolic orbits at resonance in area-preserving twist maps~\cite{meiss1992symplectic}.

\begin{figure}[htbp]
  \centering
  \begin{subfigure}{0.49\textwidth}
    \centering\includegraphics[width=\linewidth]{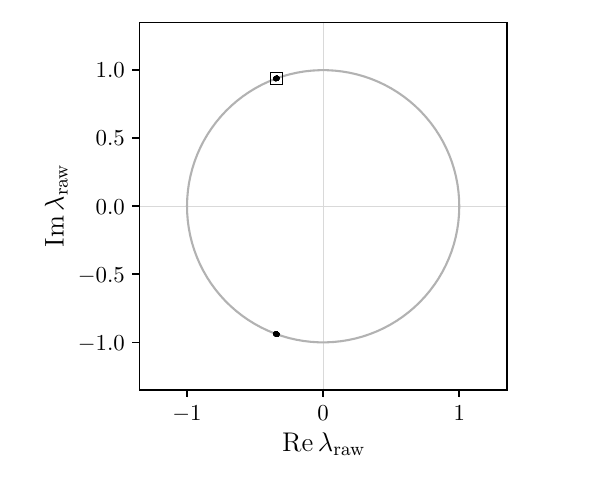}
    \caption{Raw eigenvalue $\lambda_{\mathrm{raw}}$ on the unit circle.}\label{fig:nuC_raw_full}
  \end{subfigure}\hfill
  \begin{subfigure}{0.49\textwidth}
    \centering\includegraphics[width=\linewidth]{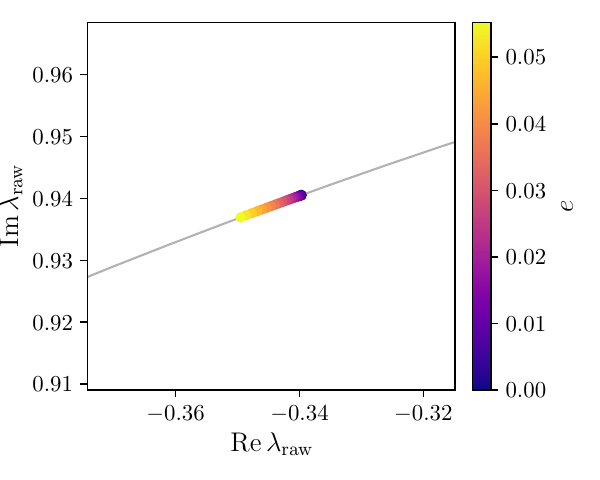}
    \caption{Zoom of the boxed region in Fig.~\ref{fig:nuC_raw_full}.}\label{fig:nuC_raw_track}
  \end{subfigure}

  \begin{subfigure}{0.49\textwidth}
    \centering\includegraphics[width=\linewidth]{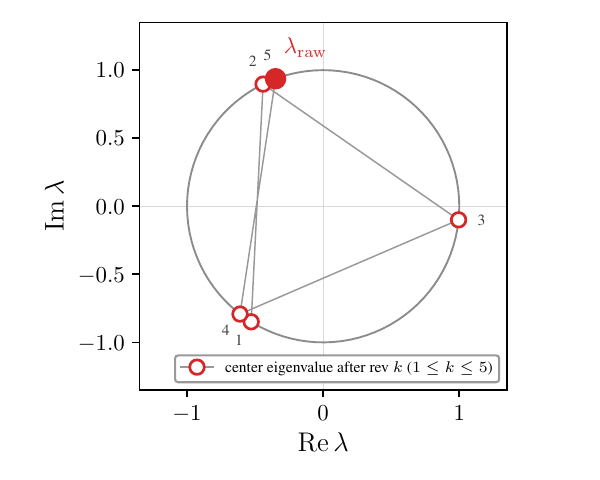}
    \caption{Per-revolution decomposition of $\lambda_{\mathrm{raw}}$ at $e=0.055$.}\label{fig:nuC_raw}
  \end{subfigure}\hfill
  \begin{subfigure}{0.49\textwidth}
    \centering\includegraphics[width=\linewidth]{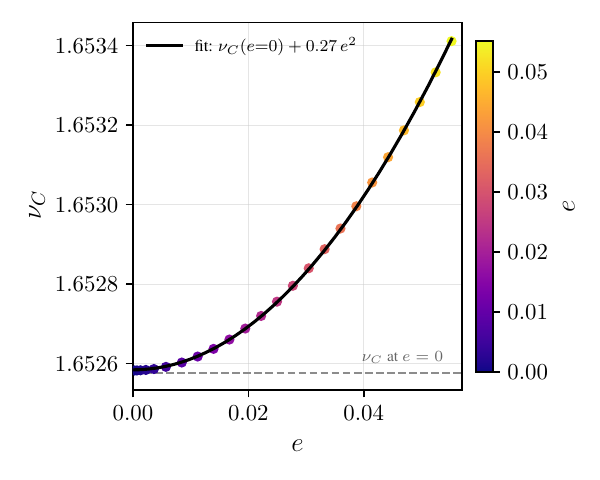}
    \caption{Center-mode frequency ($\nu_C$) versus eccentricity ($e$).}\label{fig:nuC_ecc}
  \end{subfigure}
  \caption{Center-mode frequency $\nu_C$ of the $5{:}2$ \acrshort{dro} \acrshort{po} counterpart `A' under varying eccentricities.}
  \label{fig:nuC}
\end{figure}

The normal (center) frequency, $\nu_C$, is inherited from its $e=0$ \acrshort{cr3bp} value but drifts with $e>0$~\cite{jorba1997persistence}. For illustration, consider the $p{:}q = 5{:}2$ \acrshort{po} counterparts examined in Fig.~\ref{fig:er3bp_52_continuation}, focusing on the counterpart `A' (solid line in Fig.~\ref{fig:er3bp_52_continuation}). Along this continued branch, the eigenvalue associated with the center mode is tracked. The monodromy matrix is evaluated over the subharmonic period $pP$, and the center-mode eigenvalues are denoted as ($\lambda_{\mathrm{raw}}, 1/\lambda_{\mathrm{raw}}$). This eigenvalue pair is illustrated on the unit circle in Fig.~\ref{fig:nuC_raw_full}; the change along the branch is negligible in this view. In Fig.~\ref{fig:nuC_raw_track}, a zoomed-in view is supplied (box in Fig.~\ref{fig:nuC_raw_full}), colored by their corresponding eccentricity $e$. While two eigenvalues form a reciprocal pair (as the \acrshort{er3bp} remains a Hamiltonian system), only one of the pair with $\mathrm{Im}\lambda_{\mathrm{raw}} > 0$ is plotted in Fig.~\ref{fig:nuC_raw_track} for clarity. With a subharmonic period of $5P$, the raw eigenvalue within the \acrshort{er3bp} is effectively near the fifth power of the original \acrshort{cr3bp} eigenvalue. This decomposition is illustrated in Fig.~\ref{fig:nuC_raw}, where the raw eigenvalue $\lambda_{\mathrm{raw}}$ measured for the \acrshort{po} counterpart at $e = 0.055$ is decomposed into its fifth root; note that $\lambda = \sqrt[5]{\lambda_{\mathrm{raw}}}$ is close to the original eigenvalue from the \acrshort{cr3bp} (Fig.~\ref{fig:dro_eig_psi_a}). With this property, the center-mode frequency along the subharmonic \acrshort{po} branch is tracked within the \acrshort{er3bp}, accommodating the multiple ($p$) revolutions as well as the Krein signature ($\kappa = -1$). The center-mode frequency $\nu_C$ is plotted against the eccentricity $e$ in Fig.~\ref{fig:nuC_ecc}. At $e = 0$, the frequency $\nu_C$ collapses to the original value from the \acrshort{cr3bp}. Then, the \acrshort{er3bp} evolves $\nu_C$ along a nearly quadratic function, numerically fitted to grow at $\approx 0.27 e^2$\footnote{Such quadratic behavior likely stems from the oscillatory nature of the \acrshort{er3bp} perturbation; relative to the \acrshort{cr3bp}, eccentricity enters through the pulsating factors of $\Omega_E$ (Eq.~\eqref{eq:eom_er3bp}). Upon series expansion, the first-order influence of $e$ contributes periodic terms in true anomaly ($f$) that average to zero over a forcing period, leaving a leading quadratic dependence. A full analytic treatment is beyond the present scope; the behavior is demonstrated only
numerically for this sample structure in the current work.}.

An analogous analysis is available for the incommensurate case where \acrshort{qpos} arise. The normal dynamics along a \acrshort{qpo} constitute a linear system with quasi-periodic coefficients that is generally (away from resonances) reducible to constant coefficients~\cite{jorba1992reducibility}; its Floquet-like multipliers are then well defined, and the normal behavior appears as invariant concentric circles. As such, the center-mode frequency $\nu_C$ for \acrshort{qpos} may be tracked via these multipliers. This construction is, however, numerically less robust than the \acrshort{po} monodromy matrix. Thus, throughout the current investigation, the \acrshort{po} counterparts serve as baseline cases to illustrate the stability evolution along the continuation process, with the \acrshort{qpos} invoked only where needed.

\subsubsection{Numerical Detection of Frequencies from Finite-Horizon Trajectories}
\label{sec:effective_stability}

\begin{figure}[htbp]
  \centering
  \begin{subfigure}{0.40\textwidth}
    \centering\includegraphics[width=\linewidth]{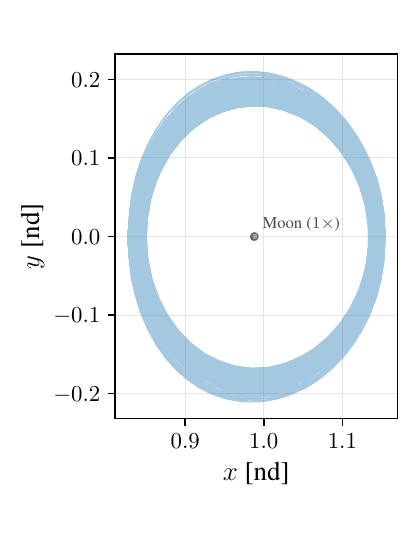}
    \caption{Geometry within the rotating frame.}\label{fig:effstab}
  \end{subfigure}\hfill
  \begin{subfigure}{0.58\textwidth}
    \centering\includegraphics[width=\linewidth]{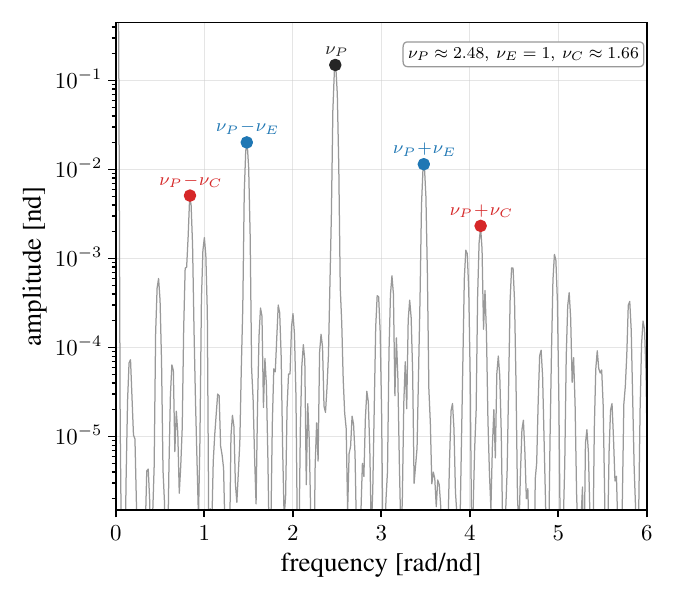}
    \caption{Spectrum of $x$.}\label{fig:spectrum}
  \end{subfigure}
  \caption{A bounded trajectory over $10$ years, initiated with a state displaced off from a \acrshort{qpo} in Fig.~\ref{fig:er3bp_qpo}, propagated within the \acrshort{er3bp} ($ e = 0.055$).}
  \label{fig:effstab_spectrum}
\end{figure}

The center-mode frequency $\nu_C$ from Sec.~\ref{sec:center_er3bp} is constructed from the linear information, e.g., the monodromy matrix for the \acrshort{po} counterparts. Whether this analysis survives as actual motion at finite amplitude is a separate, nonlinear agenda. Rather than relying on rigorous persistence theorems, this question is addressed empirically through frequency analysis over finite-horizon trajectories. The diagnostic is the spectrum itself: motion on a torus of dimension $d$ is supported on integer combinations of $d$ fundamental frequencies, so a bounded trajectory whose spectrum resolves into a small set of such frequencies over a clean background is quasi-periodic, whereas a chaotic one renders a broadband signal. In Fig.~\ref{fig:effstab}, a state perturbed slightly off a 2D \acrshort{qpo}, initially identified in Fig.~\ref{fig:er3bp_qpo}, is propagated for $10$ years in the \acrshort{er3bp} at $e=0.055$; the trajectory stays bounded over the entire span. A numerical frequency analysis, i.e., \acrfull{laskar}~\cite{laskar1999introduction}, then examines the spectrum of the $x$ coordinate (Fig.~\ref{fig:spectrum}). The dominant peak in Fig.~\ref{fig:spectrum} is the underlying $\nu_P$, with further peaks at $\nu_P\pm\nu_E$ and $\nu_P\pm\nu_C$ that expose the two remaining fundamental frequencies, the forcing frequency $\nu_E$ and the center-mode frequency $\nu_C$. The appearance of these fundamental frequencies and their combinations, over a clean background, numerically indicates the quasi-periodic (3D torus) character of the motion and the physical reality of $\nu_C$ at $e > 0$. This frequency extraction is applied throughout Secs.~\ref{sec:dro} and~\ref{sec:halo}, where the dominant peak for each bounded trajectory numerically supplies $\nu_P$.

\section{Normal-Internal Resonance Framework}
\label{sec:framework}

To investigate the impact of the resonance that simultaneously involves the center-mode frequency ($\nu_C$) and the forcing frequency ($\nu_E$), a theoretical foundation is adapted from \citet{broer2003normal}. In \citet{broer2003normal}, the term normal-internal resonance denotes a commensurability between the frequency normal to an invariant torus and the internal frequencies of the torus itself. As previously established, the normal frequency is the frequency of the center mode, $\nu_C$, while the internal frequencies denote both the orbital frequency $\nu_P$ and the forcing frequency $\nu_E$. The latter becomes internal once the forcing phase is adjoined within an extended Hamiltonian, rendering the system autonomous. The normal-internal resonance condition is formulated in Sec.~\ref{sec:resonance_condition}. Specific types of bifurcations, namely, fold and period-doubling bifurcations, are further detailed in Sec.~\ref{sec:fold} and Sec.~\ref{sec:pd}, respectively. Then, the behaviors in continuation of a family near a resonance within the \acrshort{er3bp}, resulting in existence and stability gaps, are discussed in Sec.~\ref{sec:gap}.

\subsection{Normal-Internal Resonance Condition Adapted from \texorpdfstring{\citet{broer2003normal}}{Broer et al.}}
\label{sec:resonance_condition}

The normal-internal resonance criterion is established following \citet{broer2003normal}. Recall the three frequencies introduced in Sec.~\ref{sec:center_manifold}: the orbital frequency $\nu_P = 2\pi/P$ (with $P$ specifying the period of the underlying \acrshort{cr3bp} orbit), the forcing frequency $\nu_E \equiv 1$, and the center-mode frequency $\nu_C$ supplied from the Krein-signature-corrected winding angle (Eq.~\eqref{eq:nuC})\footnote{In the spatial \acrshort{cr3bp}, two center modes $\nu_{C1}, \nu_{C2}$ may coexist, a property investigated for the L$_2$ halo family in Sec.~\ref{sec:halo}.}. A normal-internal resonance with the center mode occurs whenever
\begin{align}
    l\,\nu_C = m\,\nu_P + k\,\nu_E, \qquad l, m, k \in \mathbb{Z}, \quad l > 0, \; k \neq 0, \quad \gcd(l,m,k) = 1.
    \label{eq:resonance}
\end{align}
Note that when $l = 0$, the condition reduces to the commensurability $\nu_P{:}\nu_E = p{:}q$, i.e., $(m,k) = (q,-p)$; the $p{:}q$ notation is utilized, originally introduced in Sec.~\ref{sec:background}, to differentiate from the current normal-internal resonance where the normal frequency is involved ($l \neq 0$). Similarly, if $k = 0$, the resonance reduces to bifurcations solely within the \acrshort{cr3bp}, e.g., period-multiplying bifurcations \cite{zimovan2020near}, that remain out of scope. Thus, the restrictions $l\neq 0$ and $k \neq 0$ are incorporated. Since $(l,m,k)$ and $(-l,-m,-k)$ specify the same resonance, $l > 0$ is adopted throughout the current analysis to remove the sign ambiguity. Lastly, the condition $\gcd(l,m,k) = 1$ (greatest common divisor) in Eq.~\eqref{eq:resonance} excludes the multiples $(nl,nm,nk)$ of a solution to unambiguously specify the order of the resonance.

The integer $l$ that multiplies $\nu_C$ sets the \emph{order} of the resonance and correspondingly, the type of bifurcation encountered along a continuation process: $l = 1$ supplies a saddle-node (fold) bifurcation, $l = 2$ a period-doubling bifurcation. This prediction rests on the normal-form analysis of \citet{broer2003normal}. In this previous analysis, the baseline system is a one degree-of-freedom autonomous (thus, integrable) Hamiltonian system. Then, a quasi-periodic perturbation is introduced to the system; under the assumptions of small forcing amplitude and analyticity of the perturbation, together with Diophantine conditions among the forcing frequencies, the system is lifted to an $l$-fold covering space adapted to the resonance and reduced to a one-degree-of-freedom \emph{backbone} Hamiltonian. Accordingly, the normal form analysis supplies the qualitative type of the bifurcation and its leading-order scaling depending on $l$ (Sec.~\ref{sec:gap}). In general, the continuation of the \acrshort{pos} from the \acrshort{cr3bp} to the \acrshort{er3bp} shares similarities with the formulation discussed in \citet{broer2003normal} but does not exactly coincide, most notably in the degrees of freedom for the baseline system. In the current analysis, the manifestation of the predictions in \citet{broer2003normal} is examined \emph{numerically} rather than by deriving the normal-form structure in \citet{broer2003normal}.

Along continuations within the \acrshort{er3bp}, the resonance ratio in Eq.~\eqref{eq:resonance} may not be exactly satisfied. The effective \emph{detuning} from an exact resonance (for arbitrary $l, m, k$) is defined as,
\begin{align}
  \label{eq:offset_general}
  \delta(P, e;\; l, m, k) \;\equiv\; \,l\,\nu_C(P, e) - m\,\nu_P(P) - k\,\nu_E.
\end{align}
The continuation scheme adopted in the current analysis fixes $\nu_P$ while changing the eccentricity $e$. Thus, while the frequencies $\nu_P, \nu_E$ are fixed in Eq.~\eqref{eq:offset_general}, the center-mode frequency $\nu_C$ generally changes as $e$ evolves, e.g., as illustrated in Fig.~\ref{fig:nuC_ecc}. This drift in $\nu_C$ potentially allows an encounter with a normal-internal resonance ratio along continuation in $e$ by decreasing $|\delta|$. Another detuning is additionally introduced, constructed solely from the information available within the \acrshort{cr3bp},
\begin{align}
  \label{eq:offset}
  \delta_0(P ;\; l, m, k)  \;\equiv\; \big[\,l\,\nu_C(P) - m\,\nu_P(P) - k\,\nu_E\,\big]_{e=0},
\end{align}
i.e., $\nu_C$ is evaluated from the monodromy matrix within the \acrshort{cr3bp} ($e =0$). Equation~\eqref{eq:offset} thus relates to the required change in $\nu_C$ to exactly satisfy a given resonance condition evaluated within the \acrshort{cr3bp}. For illustration, $\delta_0(P)$ is plotted in Fig.~\ref{fig:detuning_period} for the four sample resonance ratios within the \acrshort{dro} family, i.e., $(l,m,k) = (1,0,1), (1,0,2), (1,0,3)$, and $(2,2,-1)$. Each detuning is a smooth function of period that crosses zero at the marked crossings; the smoothness follows from the smooth evolution of the center-mode frequency within the \acrshort{cr3bp} (Fig.~\ref{fig:dro_family_nuC}). Initiating from various $P$ values within the \acrshort{cr3bp}, then, the perturbation within the \acrshort{er3bp} may decrease the detuning from the resonance in magnitude (Eq.~\eqref{eq:offset_general}), a phenomenon examined separately for $l = 1$ (Sec.~\ref{sec:fold}) and $l= 2$ (Sec.~\ref{sec:pd}).

\begin{figure}[htbp]
  \centering
  \includegraphics[width=0.82\textwidth]{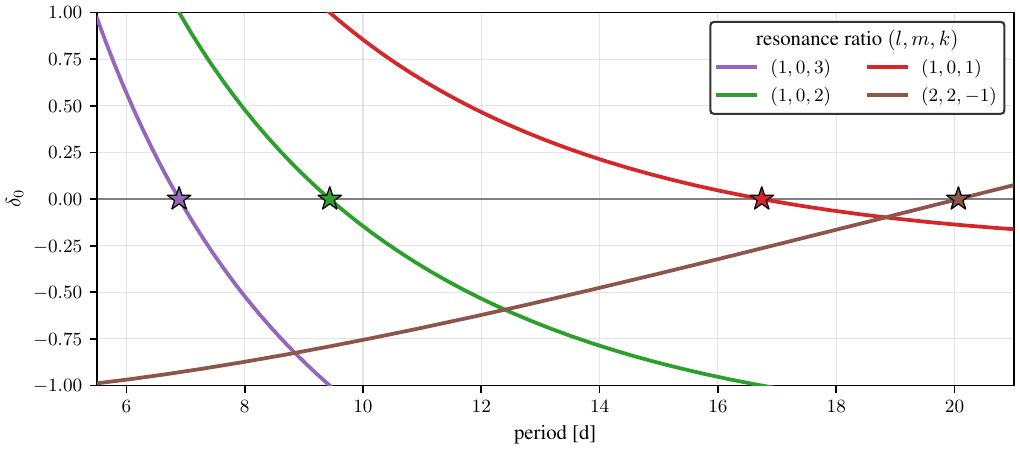}
  \caption{Detuning from four selected normal-internal resonance ratios along the \acrshort{dro} family; star markers ($\bigstar$) denote $\delta_0 = 0$ for each ratio.}
  \label{fig:detuning_period}
\end{figure}

\subsection{Fold Bifurcations ($l=1$) and Secondary Branches}
\label{sec:fold}

The resonance condition Eq.~\eqref{eq:resonance} predicts a fold (saddle-node) bifurcation when $l=1$~\cite{broer2003normal}. Within the Hamiltonian system discussed in \citet{broer2003normal}, the bifurcation is a single event with two properties: (1) the normal stability of the original tori in the unperturbed system is lost via a saddle-node bifurcation and (2) the bifurcation coincides with the resonance, i.e., the linearized normal frequency satisfies $\delta = 0$ at the bifurcation~\cite{broer2003normal}.\footnote{At the bifurcation, the equilibrium is parabolic~\cite{broer2003normal}, i.e., the linearized normal frequency vanishes relative to the resonance.} This fold bifurcation is numerically assessed within the context of continuation from the \acrshort{cr3bp} to the \acrshort{er3bp}, noting that the degrees of freedom in these models are larger compared to that of the system in \citet{broer2003normal}.

A resonance ratio at $(l, m, k) = (1, 0, 1)$ is examined within the \acrshort{dro} family for illustration, focusing on the fold bifurcation. While the exact resonance ratio ($\delta_0 = 0 $) occurs at $P\approx16.74$~days (Fig.~\ref{fig:dro_family_nuC}), two orbits in the vicinity of this period are examined: (i) $P= 12\cdot 2\pi/19\approx 17.26$~days, i.e., $p{:}q = 19{:}12$ subharmonic \acrshort{pos} and (ii) $P \approx 17.22$~days \acrshort{qpo}. Initialized at $e = 0$ with $\delta_0 \neq 0$ (Eq.~\eqref{eq:offset}), continuation in $e$ drives $\delta$ (Eq.~\eqref{eq:offset_general}) closer to zero, encountering fold bifurcations as expected from \citet{broer2003normal}.

The subharmonic \acrshort{pos} at $p{:}q = 19{:}12$ are first examined in Fig.~\ref{fig:fold_bifurcation}, noting the existence of two counterparts (`A' and `B'). The horizontal axis denotes the $x$ location at the initiating orbital apse ($x_0$), constructed at $x < 1-\mu$ (identical to the formulation adopted in Fig.~\ref{fig:er3bp_52_continuation}). The vertical axis is the eccentricity $e$ along the continuation. Starting from the \acrshort{cr3bp} \acrshort{dro} (the black circle at $e = 0$), the structures evolve into two counterparts; the one that evolves into the positive $x$ direction is recorded at the true anomaly $f = 0$ (counterpart `A'), and the one toward negative $x$ at $f = \pi$ (counterpart `B'), plotted in solid and dashed, respectively, in Fig.~\ref{fig:fold_bifurcation}. As such, two distinct curves correspond to the two counterparts for this resonance ratio $p{:}q =19{:}12$. The continuation demonstrates a nonmonotonic evolution in $e$ along both counterparts, in contrast to the off-resonance behavior previously established in Fig.~\ref{fig:er3bp_52_continuation}; the eccentricity increases but hits an extremum near $e_{\mathrm{fold}}\approx 0.037$, and turns back toward zero eccentricity. This bifurcation signifies a fold bifurcation (saddle-node, marked by the pink circles in Fig.~\ref{fig:fold_bifurcation}). Two sides ($f = 0$, $f = \pi$) return to $e = 0$ that correspond to two distinct structures within the \acrshort{cr3bp} that are different from the original \acrshort{dro}\footnote{These returned structures belong to the period-$19$ multiplied family from the \acrshort{dro}, i.e., the resonant structures within the \acrshort{cr3bp} between $\nu_P$ and $\nu_C$ (resonance where $k = 0$ in Eq.~\eqref{eq:resonance}) \cite{park2025characterization}.}. Then, from these distinct \acrshort{cr3bp} structures at $e = 0$, the phase ($f$) is switched between $0$ and $\pi$ that further continues the curve. The curve is colored differently along continuation. The original branch is defined from the original \acrshort{cr3bp} \acrshort{po} to the fold bifurcation, colored in blue; the folded branch is defined from the fold bifurcation to the return to $e = 0$, colored in red. The secondary branch is defined from this return through the rest of the continuation, colored in green.

The evolution of the branches is further detailed, focusing on the counterpart `A', continuing in the positive $x$ direction in Fig.~\ref{fig:fold_bifurcation}. Upon the fold bifurcation, the original and folded branches annihilate each other. As such, depending on the eccentricity level, there exist $3$ ($e < e_{\mathrm{fold}}$) or $1$ ($ e >  e_{\mathrm{fold}}$) detectable\footnote{Detectable through the \emph{continuation} process. The existence of broken branches cannot be entirely eliminated. While \emph{jumping} to unknown, only potentially existing, structures is challenging in general, it is sometimes possible through a grid search \cite{peng2015stability}, deliberate jumping utilizing the tangent information of the existing branches \cite{henry2023quasi, sanaga2025leveraging}, and through an alternative dimension where the broken branches are linked \cite{sanaga2025unified}.} counterparts along the continuation \cite{broer2003normal,henrard1983}. The orbital geometries of sample \acrshort{pos} along these branches are illustrated in Fig.~\ref{fig:fold_orbits}. The three configurations along the original, folded, and secondary branches at $e = 0.02 < e_{\mathrm{fold}}$ are depicted in Figs.~\ref{fig:fold_orbit_og}--\ref{fig:fold_orbit_sb02}, respectively. The geometry at a higher eccentricity value, $e = 0.045 > e_{\mathrm{fold}}$, is illustrated in Fig.~\ref{fig:fold_orbit_sb045}, rendering only one counterpart located along the secondary branch. The geometries generally expand in the configuration space ($x$-$y$) along the continuation; the secondary branch initiates from a $\nu_P{:}\nu_C$ period-multiplied member in the \acrshort{cr3bp}, so the geometries' wider expansion in the position space originates from the center-manifold motion of $\nu_C$, in contrast to the tighter loops of the orbit along the original branch. There is no claim that the behavior depicted in Fig.~\ref{fig:fold_bifurcation} applies uniformly to every $p{:}q$ resonant ratio across every family. See \citet{park2025characterization} for more intricate behaviors, including (i) multiple fold bifurcations along a single continuation and (ii) dissimilar behavior between the two counterparts.

A nearby \acrshort{qpo} with a period of $P\approx 17.22$~d is continued and plotted within Fig.~\ref{fig:fold_bifurcation} in gray, in comparison with the \acrshort{po} continuation. Recall that only one \acrshort{qpo} counterpart exists that tracks the combined behavior of the two nearby subharmonic \acrshort{po} counterparts, similar to Fig.~\ref{fig:er3bp_52_continuation}. Existence of fold bifurcations, and the generation of secondary branches commonly occurs for both \acrshort{pos} and the nearby \acrshort{qpo}. However, the \acrshort{qpo} continuation terminates near $ e\approx 0.02$ along the secondary branch; this location signifies the inherent numerical difficulty in constructing the \acrshort{qpo} as the orbital geometries expand in the configuration space and the invariant curve becomes increasingly complex (Sec.~\ref{sec:continuation}). Even with this challenge, the similarity between the \acrshort{po} and \acrshort{qpo} is notable in Fig.~\ref{fig:fold_bifurcation}.

\begin{figure}[htbp]
  \centering
  \includegraphics[width=\textwidth]{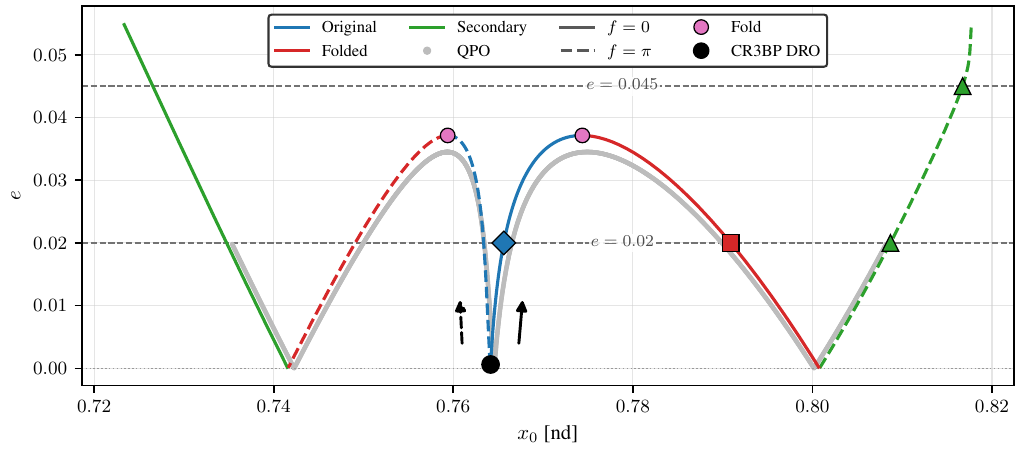}
  \caption{Continuation diagram for the \acrshort{dros} near the $(l,m,k) = (1,0,1)$ resonance: $p{:}q=19{:}12$ ($P \approx 17.26$~days), with a nearby \acrshort{qpo} ($P \approx 17.22$~days) overlaid.}
  \label{fig:fold_bifurcation}
\end{figure}

\begin{figure}[htbp]
  \centering
  \begin{subfigure}{0.245\textwidth}
    \centering\includegraphics[width=\linewidth]{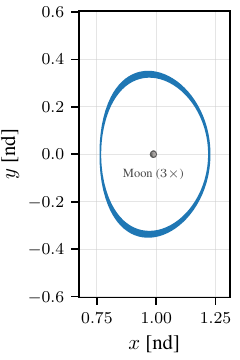}
    \caption{Original, $e=0.02$.}\label{fig:fold_orbit_og}
  \end{subfigure}\hfill
  \begin{subfigure}{0.245\textwidth}
    \centering\includegraphics[width=\linewidth]{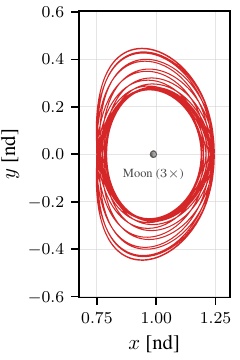}
    \caption{Folded, $e=0.02$.}\label{fig:fold_orbit_f1}
  \end{subfigure}\hfill
  \begin{subfigure}{0.245\textwidth}
    \centering\includegraphics[width=\linewidth]{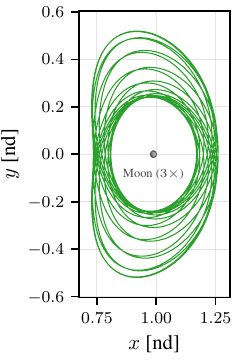}
    \caption{Secondary, $e=0.02$.}\label{fig:fold_orbit_sb02}
  \end{subfigure}\hfill
  \begin{subfigure}{0.245\textwidth}
    \centering\includegraphics[width=\linewidth]{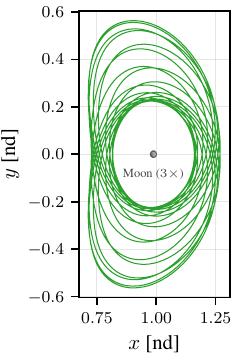}
    \caption{Secondary, $e=0.045$.}\label{fig:fold_orbit_sb045}
  \end{subfigure}
  \caption{$x$-$y$ projections of the \acrshort{dros} at the eccentricity slices marked in Fig.~\ref{fig:fold_bifurcation}.}
  \label{fig:fold_orbits}
\end{figure}

The eigenstructure of the monodromy matrix for the $19{:}12$ subharmonic \acrshort{pos} is now examined along the branches in Fig.~\ref{fig:fold_bifurcation}. Recalling that the \acrshort{pcr3bp} and \acrshort{per3bp} are leveraged for the \acrshort{dros}, only two reciprocal eigenvalue pairs are traced. Initially at $e = 0$ (\acrshort{pcr3bp}), these pairs correspond to the trivial and center eigenvalues. As nonzero eccentricity $e > 0$ is introduced, the trivial pair evolves to center and saddle within the \acrshort{er3bp} for the $ f= 0$ and $f = \pi$ counterparts, respectively (Sec.~\ref{sec:center_er3bp}). The pairs originating from the trivial and center pairs from the \acrshort{cr3bp} are thus denoted as ``ex-trivial'' and ``ex-center'' pairs, respectively. These two pairs are traced separately for the two counterparts (`A' and `B') in Fig.~\ref{fig:fold_eig}. The two pairs carry different information along the continuation process, and separating their roles near the resonance clarifies the discussion that follows.

The eigenvalue pairs are first illustrated for the counterpart `A' in Fig.~\ref{fig:fold_eig_a}. The horizontal axis denotes dislocation from the \acrshort{cr3bp}'s initial $x$ along the continuation, $|x_0|$. This variable demonstrates a monotonic growth from the reference (Fig.~\ref{fig:fold_bifurcation}) and is thus adopted in the figures in place of the eccentricity that folds along the continuation. The range of $|x_0|$ covers from the initial \acrshort{cr3bp} \acrshort{dro} to the return to $e = 0$ (Fig.~\ref{fig:fold_bifurcation}). The vertical axis is the stability index $s$ defined as the sum of the reciprocal eigenvalue pair; raw eigenvalues are adopted that are supplied from the monodromy matrix in the \acrshort{er3bp}, constructed over the total period (cf. Fig.~\ref{fig:nuC_raw_full}). Stability information for the pairs is classified into trivial (T, $s = 2$), center (C, $|s| < 2$), and saddle (S, $|s| > 2$). The ex-trivial and ex-center pairs are colored in emerald and orange, respectively, in Fig.~\ref{fig:fold_eig_a}. Then, the solid and dashed portions along the lines denote the locations where the pairs are center (C) and saddle (S), respectively. Two $|x_0|$ values are marked with vertical lines within Fig.~\ref{fig:fold_eig_a}. The first, a gray solid line, specifies the fold bifurcation at $e = e_{\mathrm{fold}}$, corresponding to the local maximum along the continuation for the counterpart `A' in Fig.~\ref{fig:fold_bifurcation}. Along the decreasing eccentricity, another value at $e \approx 0.035$ is marked with the dashed black line; here, the two pairs (ex-trivial and ex-center) \emph{nearly} cross, illustrated further in the zoom within Fig.~\ref{fig:fold_eig_b}. Stability change occurs for the ex-trivial pair that initiates with center (C) at $0 < e < e_{\mathrm{fold}}$; it turns to saddle (S) after the fold bifurcation. At the fold bifurcation, the pair is exactly at $1$ (trivial, T) \cite{park2025characterization}. The center-mode frequency $\nu_C$ at this bifurcation is tracked via examining the ex-center eigenvalue, following the process in Sec.~\ref{sec:center_er3bp} (accommodating the multiple revolutions from $p = 19$); note that while the stability index in Fig.~\ref{fig:fold_eig} is plotted from the raw eigenvalues, the quoted $\nu_C$ employs the Krein-signature-corrected winding angle per revolution (cf. Fig.~\ref{fig:nuC_ecc}). At the fold bifurcation, $\nu_C \approx 0.986$ falls short of the resonance value $\nu_C = 1 = \nu_E$ that satisfies the ratio $(l,m,k) = (1, 0, 1)$ in Eq.~\eqref{eq:resonance}. The fold bifurcation thus occurs at $\delta \approx -0.014$, in contrast to the system in \citet{broer2003normal}, where the bifurcation and the resonance coincide. That system admits a single eigenvalue pair, associated with the normal frequency, whereas the monodromy matrix of the subharmonic \acrshort{pos} in the \acrshort{per3bp} carries two, i.e., the ex-trivial and ex-center pairs. Here, the ex-trivial pair reaches $+1$ at the fold bifurcation while the ex-center pair remains off resonance. This resonance is exactly satisfied when $\nu_C$ is unity; backtracking from Eq.~\eqref{eq:nuC}, this condition requires $\lambda_{\mathrm{raw}} = 1$. However, such a location is not crossed due to the ``near-miss'' behavior in Fig.~\ref{fig:fold_eig_b}. The ex-trivial and ex-center pairs do not intersect; they remain saddle ($|s| > 2$) and center ($|s| < 2$), respectively. The near-miss in Fig.~\ref{fig:fold_eig_b} is reminiscent of a broken bifurcation, where the two eigenvalue pairs approach $+1$ without an exact crossing. From this behavior, $\nu_C = 1$ is not encountered throughout the continuation, i.e., the ex-center pair's stability index $s$ remains below $2$ and $\lambda_{\mathrm{raw}} = 1$ is not reached. After this near-miss behavior, the ex-trivial pair grows farther from $s = 2$; the ex-trivial pair effectively takes over the role of the ex-center, continuing beyond the trend that the ex-center follows prior (Fig.~\ref{fig:fold_eig_a}). The loss of center-mode stability through a fold bifurcation at $\delta = 0$ (a single event) from \citet{broer2003normal} thus manifests as two distinct events for counterpart `A': (1) fold bifurcation where the ex-trivial pair loses stability and (2) near-miss (technically not a bifurcation) where no stability change occurs (Fig.~\ref{fig:fold_eig_b}) but the labels for the ex-trivial and ex-center pairs are effectively exchanged (Fig.~\ref{fig:fold_eig_a}). Beyond the near-miss the trend that the ex-center pair previously follows is carried by the ex-trivial pair that becomes saddle ($s > 2$).

Eigenvalue pairs are similarly traced for the other counterpart, `B', in Fig.~\ref{fig:fold_eig_c}. In contrast to the counterpart `A', the ex-trivial pair initiates as a saddle (S). Then, upon reaching the fold bifurcation, the ex-trivial pair turns to a center (C). At this location, $\nu_C \approx 0.986$, consistent with the counterpart `A'; the ex-center pair again remains off resonance ($\delta \neq 0$). As the ex-center pair moves closer to unity along the complex unit circle, the ex-trivial pair is already on the unit circle, in the vicinity of unity. A Krein collision consequently occurs as these two pairs collide on the unit circle, leaving it as a complex quadruplet. The zoomed-in view in Fig.~\ref{fig:fold_eig_d} isolates this event, where the shaded purple interval marks the extent of the quadruplet. Within this interval a single purple curve replaces the two stability indices plotted elsewhere. The stability index $s = \lambda_{\mathrm{raw}} + 1/\lambda_{\mathrm{raw}}$ is real only when $\lambda_{\mathrm{raw}}$ lies on the unit circle or on the real axis, and a quadruplet lies on neither, so the two indices become complex conjugates that share one real part; this real part is plotted in purple within Fig.~\ref{fig:fold_eig_d}. The interval is terminated by a collision on the real axis, where the quadruplet splits into two real reciprocal pairs; two saddle pairs remain beyond it. Because the ex-trivial and ex-center pairs mix at the Krein collision, their separate identities do not persist, and the segments beyond the interval are drawn in a separate color (gray) in Figs.~\ref{fig:fold_eig_c} and~\ref{fig:fold_eig_d}. Thus, the single event from \citet{broer2003normal} manifests as two separate events for counterpart `B': (1) fold bifurcation where the ex-trivial pair turns from saddle to center and (2) collisions of the two pairs that change the stability of both pairs (Fig.~\ref{fig:fold_eig_d}) and mix their labels (ex-trivial, ex-center).

The stability structures and their evolution along the continuation process in Fig.~\ref{fig:fold_eig} are summarized in Table~\ref{tab:fold_eigenstructure}. Both counterparts decompose the single-event prediction of \citet{broer2003normal} into two distinct events. The first event, the fold bifurcation, only changes the stability of the ex-trivial pair and is common to both counterparts. The second event differs between the counterparts but implies a similar consequence: focusing on the global trend rather than the continuous trace, the original center mode evolves to a saddle mode. For `A' this shift occurs without any eigenvalue leaving the unit circle through a near-miss event (Fig.~\ref{fig:fold_eig_b}), whereas for `B' the destabilization takes the form of a Krein collision (Fig.~\ref{fig:fold_eig_d}). The focus of the present analysis is primarily numerical. The analysis establishes the existence of the fold bifurcation near a ratio $(l,m,k) = (1, 0, 1)$ for a sample subharmonic \acrshort{po} at $p{:}q = 19{:}12$, rather than a complete theoretical treatment. A systematic study of other resonance ratios and the global structure of these bifurcations is left to future work, as is the detailed stability manifestation of the fold along the \acrshort{qpo} continuation.

\begin{figure}[htbp]
  \centering
  \begin{subfigure}{0.49\textwidth}\centering
    \includegraphics[width=\linewidth]{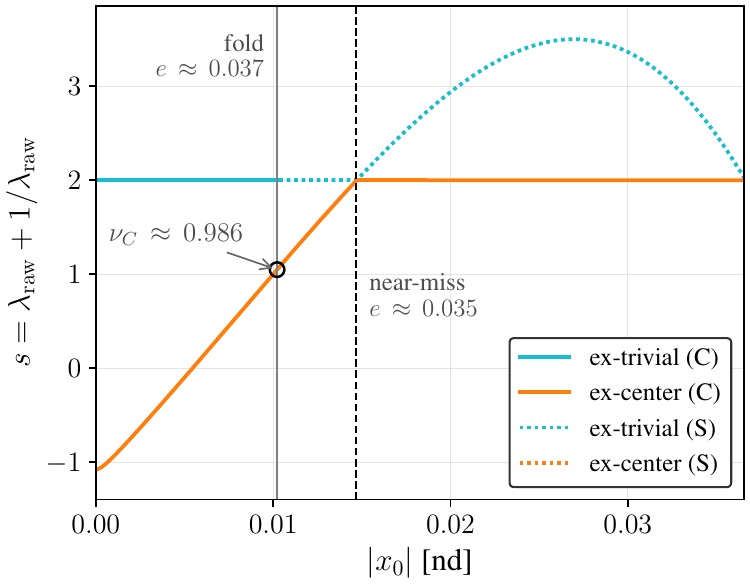}
    \caption{Counterpart `A' ($f=0$).}\label{fig:fold_eig_a}
  \end{subfigure}\hfill
  \begin{subfigure}{0.49\textwidth}\centering
    \includegraphics[width=\linewidth]{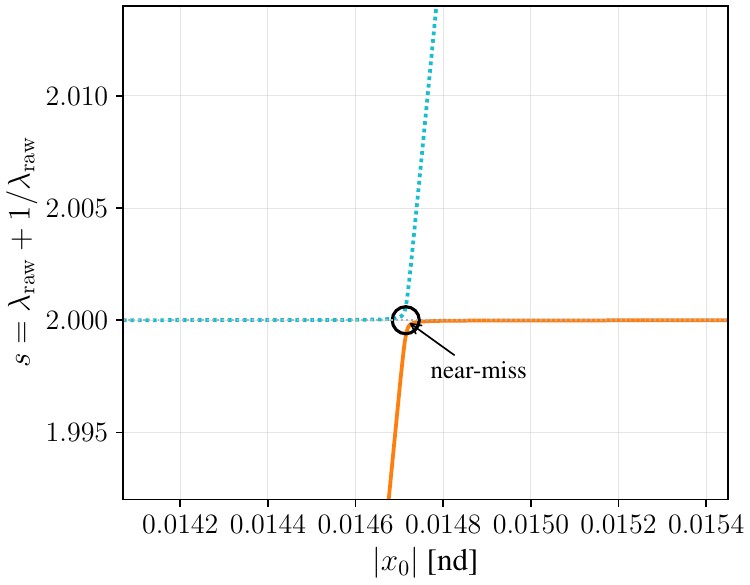}
    \caption{Counterpart `A': near-miss zoom.}\label{fig:fold_eig_b}
  \end{subfigure}

  \begin{subfigure}{0.49\textwidth}\centering
    \includegraphics[width=\linewidth]{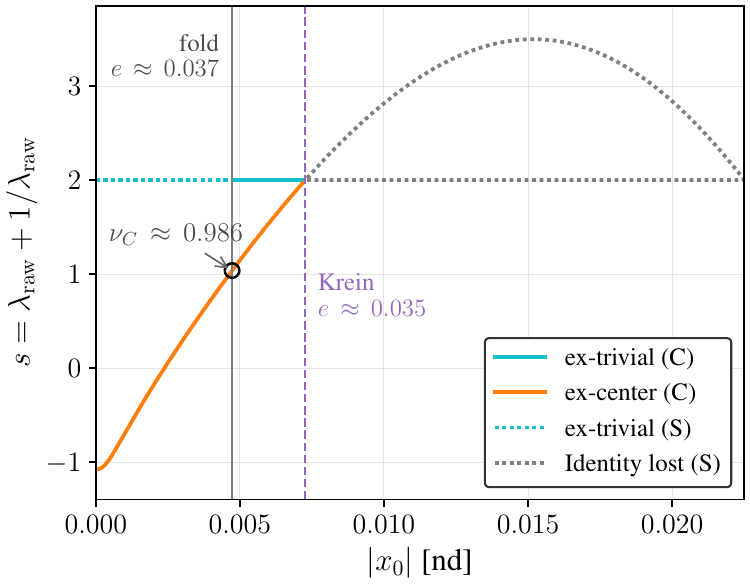}
    \caption{Counterpart `B' ($f=\pi$).}\label{fig:fold_eig_c}
  \end{subfigure}\hfill
  \begin{subfigure}{0.49\textwidth}\centering
    \includegraphics[width=\linewidth]{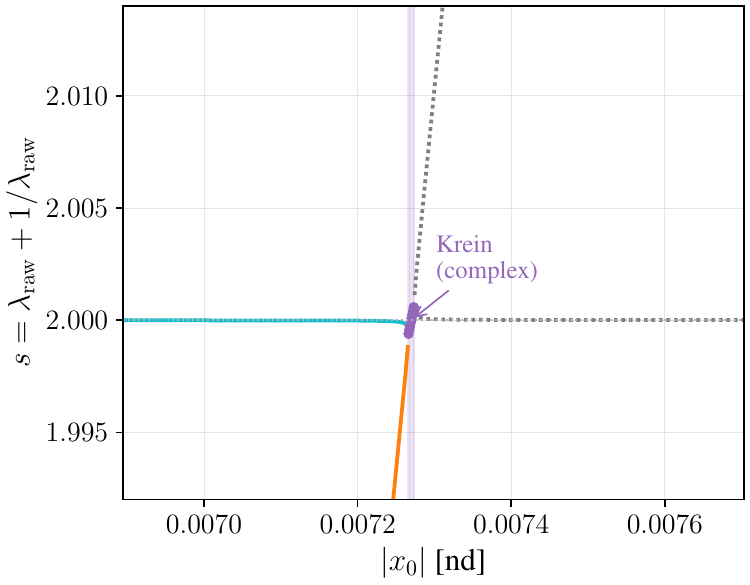}
    \caption{Counterpart `B': Krein zoom.}\label{fig:fold_eig_d}
  \end{subfigure}
  \caption{Stability index $s=\lambda_{\mathrm{raw}}+1/\lambda_{\mathrm{raw}}$ along the continuation of the two $19{:}12$ \acrshort{po} counterparts.}
  \label{fig:fold_eig}
\end{figure}

\begin{table}[htbp]
  \centering
  \caption{Eigenstructure of the $p{:}q =19{:}12$ \acrshort{er3bp} \acrshort{po} continuation with a fold bifurcation following Fig.~\ref{fig:fold_eig}. Characters T, C, S denote trivial, center, and saddle pairs, respectively, and an arrow denotes a change of character across the stage indicated.}
  \label{tab:fold_eigenstructure}
  \begin{tabular}{llcccl}
    \toprule
    counterpart & pair & $e \to 0^+$ & at fold & As $\nu_C \to 1$ & mechanism as $\nu_C \to 1$ \\
    \midrule
    \multirow{2}{*}{A ($f=0$)}   & ex-trivial & T $\rightarrow$ C & C $\rightarrow$ S & S & \multirow{2}{*}{near-miss (Fig.~\ref{fig:fold_eig_b})} \\
                                 & ex-center  & C & C & C & \\
    \cmidrule(lr){1-6}
    \multirow{2}{*}{B ($f=\pi$)} & ex-trivial & T $\rightarrow$ S & S $\rightarrow$ C & \multirow{2}{*}{S, S (identities lost)} & \multirow{2}{*}{Krein (Fig.~\ref{fig:fold_eig_d})} \\
                                 & ex-center  & C & C & & \\
    \bottomrule
  \end{tabular}
\end{table}

\subsection{Period-Doubling Bifurcations ($l=2$)}
\label{sec:pd}

For $l = 2$, the resonance condition in Eq.~\eqref{eq:resonance} predicts a \acrfull{pd} bifurcation. The contrast with the fold bifurcation ($l = 1$ of Sec.~\ref{sec:fold}) is notable: (1) the period-doubling bifurcations alter the normal stability of the original branch but do not terminate it and (2) the period-doubling bifurcations occur exactly at the resonance ($\delta = 0$), as the ex-center pair itself undergoes the bifurcation. For the \acrshort{dro} family, a sample resonance occurs at $(l,m,k) = (2,2,-1)$, near a period of $20.06$~d. Two orbits in the vicinity of this period are examined: (i) the $p{:}q = 4{:}3$ subharmonic \acrshort{po} at $P \approx 20.49$~d, and (ii) a nearby \acrshort{qpo} at $P \approx 20.39$~d.

The subharmonic \acrshort{po} at $p{:}q = 4{:}3$ is examined first, following the counterpart `A' (convention introduced in Sec.~\ref{sec:continuation} for an even $p$). The continuation is illustrated in Fig.~\ref{fig:pd_split}. The horizontal axis is the $x$ location of the orbital apse constructed at $x < 1-\mu$ recorded at the true anomaly value $f = \pi$; this phase supplies the section where the two period-doubled branches are better visually separated. The vertical axis is the $e$ along the continuation. Starting from the \acrshort{cr3bp} \acrshort{dro} at $e = 0$ (the black circle), the original branch is drawn in dark blue and the period-doubled branch that emanates from the bifurcation in light blue; solid and dotted portions denote center (C) and saddle (S), respectively, and the brown diamond marks the period-doubling bifurcation. Two features separate this continuation from the fold in Fig.~\ref{fig:fold_bifurcation}. First, the eccentricity grows monotonically along the original branch rather than turning at an extremum; hence, the abscissa in Fig.~\ref{fig:pd_eig} is $e$, whereas $|x_0|$ is adopted in Fig.~\ref{fig:fold_eig} in place of an eccentricity that folds. Second, the original branch persists across the bifurcation at $e_{\mathrm{PD}} \approx 0.0473$, losing stability but not existence itself. The eigenstructure of the monodromy matrix in Fig.~\ref{fig:pd_eig} locates the mechanism, with the vertical axis again the stability index $s = \lambda_{\mathrm{raw}} + 1/\lambda_{\mathrm{raw}}$ for each of the two reciprocal pairs and the same coloring as Fig.~\ref{fig:fold_eig}. The ex-trivial pair remains on the unit circle throughout, staying close to $s = +2$ and not participating in the bifurcation. The ex-center pair drifts downward from its \acrshort{cr3bp} value, reaches $s = -2$ (i.e., a pair of eigenvalues at $-1$) at $e_{\mathrm{PD}}$, and leaves the unit circle beyond it. At $e_{\mathrm{PD}}$, the resonance condition in Eq.~\eqref{eq:resonance} is exactly satisfied ($\delta = 0$). While the fold bifurcations along continuations from the \acrshort{cr3bp} to \acrshort{er3bp} manifest in two separate events (Sec.~\ref{sec:fold}), the period-doubling bifurcation occurs as a single event where the bifurcation coincides with the resonance $\delta = 0$.

A nearby \acrshort{qpo} at $P \approx 20.39$~d is continued in the same manner and overlaid in Fig.~\ref{fig:pd_split} in gray, with its doubled branch in light gray. The similarities between the subharmonic \acrshort{pos} and this nearby \acrshort{qpo} are notable. The period-doubling bifurcation is present and the original branch continues through it. The eccentricity where the bifurcation occurs shifts, $e_{\mathrm{PD}} \approx 0.0359$ against $0.0473$ for the \acrshort{po}, as the underlying $\nu_P$ differs. The \acrshort{qpo} continuation is numerically less robust. The invariant curve grows increasingly complex along the continuation (Sec.~\ref{sec:continuation}); both the original and period-doubled branches do not continue to the desired eccentricity value at $e = 0.055$.

\begin{figure}[htbp]
  \centering
  \begin{subfigure}{0.49\textwidth}
    \centering\includegraphics[width=\linewidth]{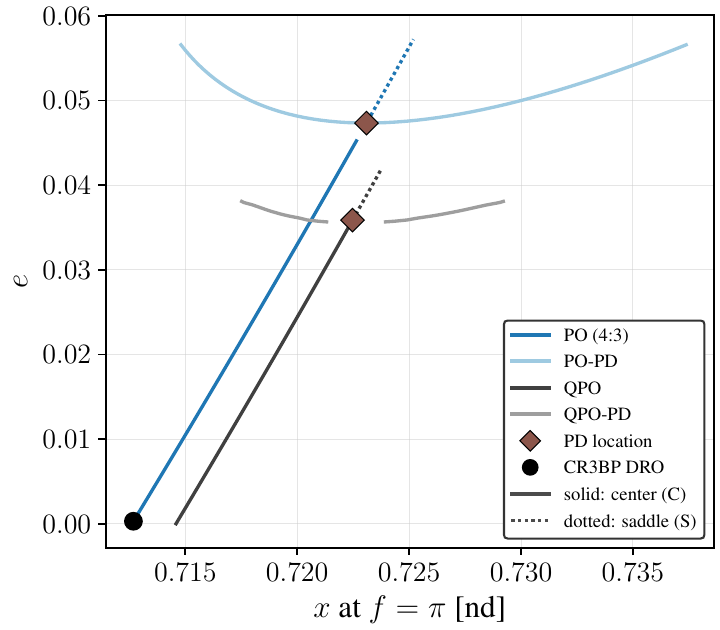}
    \caption{Continuation diagram: $p{:}q=4{:}3$ \acrshort{po} ($P\approx20.49$~d) and a nearby \acrshort{qpo} ($P\approx20.39$~d).}\label{fig:pd_split}
  \end{subfigure}\hfill
  \begin{subfigure}{0.49\textwidth}
    \centering\includegraphics[width=\linewidth]{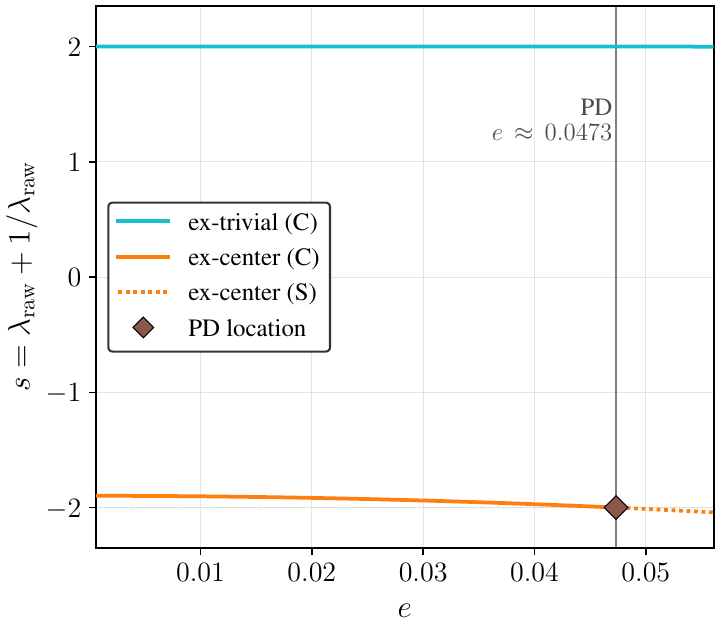}
    \caption{Stability index along the continuation of the $4{:}3$ \acrshort{po} counterpart `A'.}\label{fig:pd_eig}
  \end{subfigure}
  \caption{Continuation of the \acrshort{dros} near the $(l,m,k) = (2,2,-1)$ resonance.}
  \label{fig:pd}
\end{figure}

\subsection{Resonance Gap within a Family of Orbits}
\label{sec:gap}

The resonance-induced bifurcations in Secs.~\ref{sec:fold} and~\ref{sec:pd} are not isolated events. Although the preceding subsections examine them along the continuation evolution for individual structures, the bifurcations actually occur within an interval of neighboring family members, whose center-mode frequencies pass through the resonance at their own eccentricities. Collectively, these bifurcations open a resonance ``gap''~\cite{broer2003normal} in the family, an interval where the original branch either terminates (existence gap, $l = 1$) or loses its normal stability (stability gap, $l = 2$). The detuning $\delta_0(P)$ in Eq.~\eqref{eq:offset} records the departure of a \acrshort{cr3bp} family member, parameterized by its period, from a specific resonance condition before any perturbation is applied; the crossing period (stars in Fig.~\ref{fig:detuning_period}) is denoted as $P_*$. This detuning relates to the level of perturbation $e$ the member requires before the resonant bifurcation is reached; a member with larger $|\delta_0|$ is expected to fold (or period-double) only at a larger eccentricity. The precise relation between the bifurcating $e$ and $\delta_0$ depends mainly on $l$ and $|k|$, following the normal-form analysis of~\citet{broer2003normal} as applied below.

For $l = 1$ the relevant normal form is that of a saddle-node bifurcation. For a given resonant forcing amplitude (denoted $A$ in \citet{broer2003normal}), two equilibria collide and annihilate at a critical detuning $\delta_0$ (Eq.~\eqref{eq:offset}), denoted $\delta_{CS}$ in \citet{broer2003normal}, that scales as $A^{2/3}$. In the current investigation this amplitude is supplied by the \acrshort{er3bp} forcing terms. Within the normal form, $A$ is the effective amplitude of the single resonant mode selected by $(l,m,k)$, at the harmonic $|k|$ of the forcing angle. That harmonic enters the \acrshort{er3bp} through $1/(1+e\cos f)$ in $\Omega_E$ from Eq.~\eqref{eq:eom_er3bp}, whose $|k|$-th Fourier coefficient is $\mathcal{O}(e^{|k|})$ as $e \to 0$. For $|k| \geq 2$, products of the lower-order harmonics contribute at the same order, and $A \sim e^{|k|}$ is retained. As such, the folding eccentricity generally follows,
\begin{align}
  \label{eq:fold_scaling}
  e_{\mathrm{fold}} \;\propto\; \left(-\,\mathrm{sgn}(c)\,\delta_0\right)^{3/(2|k|)},
\end{align}
where $c$ denotes the second Birkhoff coefficient of the center mode, i.e.\ the amplitude dependence of the center-mode frequency at fixed $\nu_P$, and $\mathrm{sgn}$ is the signum function. Two properties follow. First, the gap is \emph{one-sided}. The folding eccentricity in Eq.~\eqref{eq:fold_scaling} is positive, so a fold requires $\mathrm{sgn}(\delta_0) = -\mathrm{sgn}(c)$. From Fig.~\ref{fig:detuning_period}, $\delta_0$ demonstrates a monotonic evolution with respect to $P$ along the \acrshort{dro} family at the illustrated ratios. As such, the gap is also one-sided in $P$ at these ratios; the wedge opens toward one side with respect to $\delta_0 = 0$. Family members lying on the opposite side of $P_*$ never reach the saddle-node bifurcation as the perturbation $e$ pushes $\nu_C$ in the opposite direction, increasing $|\delta|$. Second, the opening steepens with harmonic order. The exponent $3/(2|k|)$ in Eq.~\eqref{eq:fold_scaling} decreases with $|k|$ and, since $|\delta_0| \ll 1$ in the \emph{vicinity} of the crossing where the wedge is defined, higher-order resonances fold only at a larger eccentricity value for a given detuning; their gaps are narrower and rise more steeply from the tip. Equation~\eqref{eq:fold_scaling} is illustrated schematically in Fig.~\ref{fig:resonance_band_fold}, with the detuning $\delta_0$ on the horizontal axis and eccentricity on the vertical; the tip sits at the exact resonance ($\delta_0 = 0$, the \acrshort{cr3bp} crossing $P_*$) as $e \to 0$, and the one-sided wedge opens toward one sign of $\delta_0$; here, $c < 0$ by assumption in Eq.~\eqref{eq:fold_scaling}. In the blue region of Fig.~\ref{fig:resonance_band_fold} the resonant orbit persists along its continuation; on crossing the fold boundary into the red region, the original branch annihilates with its fold counterpart and disappears. The existence gap is thus defined with respect to the original branch; a secondary branch may survive beyond it, as the green branch does in Fig.~\ref{fig:fold_bifurcation}. The boundary marks the fold itself: as the eigenstructure in Sec.~\ref{sec:fold} demonstrates (Fig.~\ref{fig:fold_eig}), each member folds before its center mode reaches exact resonance $\delta \approx 0$ along its own continuation, and it is this fold eccentricity that Eq.~\eqref{eq:fold_scaling} predicts. Only the exponent is fixed a~priori by the harmonic order $|k|$. The coefficient in the power law and the sign of $c$ (and with it, the period direction of the gap opening) are not evaluated directly here; they are approximated numerically from the set of continuation behaviors in Sec.~\ref{sec:dro}.

The period-doubling bifurcation ($l = 2$) admits a parallel description, differing in several respects. Its normal form is a pair of Hamiltonian pitchforks rather than a single saddle-node bifurcation; the resonant amplitude ($A$) again grows with the perturbation magnitude, but here the two boundaries are \emph{linear} in that amplitude. Following \citet{broer2003normal}, the period-doubling eccentricity is given by,
\begin{align}
  \label{eq:pd_scaling} e_{\mathrm{PD}} \propto |\delta_0|^{1/|k|}.
\end{align}
Because the two pitchforks lie on either side of the crossing, the wedge is \emph{two-sided}, a symmetric V-shaped structure rather than a one-sided cliff (Fig.~\ref{fig:resonance_band_pd}).\footnote{These leading-order relationships neglect the $\mathcal{O}(e^2)$ shift in $\nu_C$ observed in Sec.~\ref{sec:center_er3bp}, which becomes comparable to the critical detuning as $|k|$ increases. The influence of this shift on the gap boundaries is beyond the scope of the current investigation.} Between the two arms the resonant orbit persists but is normally hyperbolic, resulting in the stability gap. Outside the two-sided wedge, it remains normally elliptic. Unlike the fold bifurcation, no branch is annihilated; the gap induced by the period-doubling bifurcation relates to stability, not existence itself. The eccentricity continuations that realize this stability gap, together with fits of the scaling relation in Eq.~\eqref{eq:pd_scaling}, are examined for the \acrshort{dro} family in Sec.~\ref{sec:dro_12}.

\begin{figure}[htbp]
  \centering
  \begin{subfigure}{0.49\textwidth}\centering
    \includegraphics[width=\linewidth]{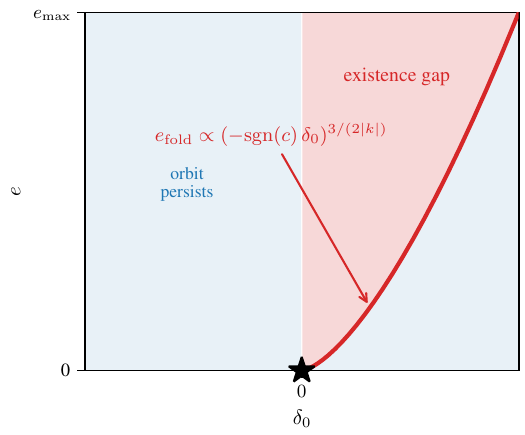}
    \caption{$l=1$: existence gap within a  one-sided wedge.}\label{fig:resonance_band_fold}
  \end{subfigure}\hfill
  \begin{subfigure}{0.49\textwidth}\centering
    \includegraphics[width=\linewidth]{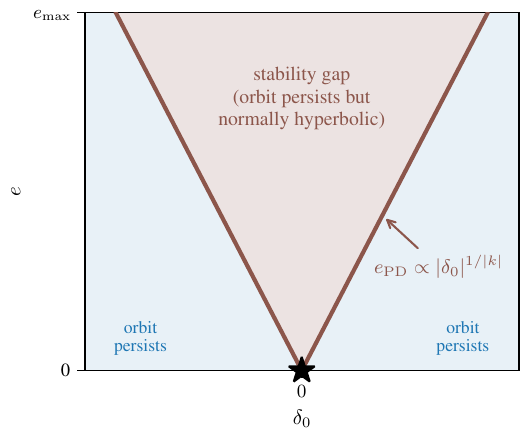}
    \caption{$l=2$: stability gap within a two-sided wedge.}\label{fig:resonance_band_pd}
  \end{subfigure}
  \caption{Schematic of the predicted resonance gap \cite{broer2003normal} in the (detuning, eccentricity) plane; the tip (star) is the \acrshort{cr3bp} crossing in Fig.~\ref{fig:detuning_period} ($\delta_0=0$, $e\to0$).}
  \label{fig:resonance_band}
\end{figure}

\section{Case Study 1: DRO Family}
\label{sec:dro}

The \acrshort{dro} family serves as a baseline case to illustrate the normal-internal resonance gaps. The \acrshort{dro} family across the \acrshort{cr3bp} and \acrshort{er3bp} ($0\leq e \leq 0.055$) is illustrated in Sec.~\ref{sec:dro_family}. The fold bifurcations near the $(l, m, k) = (1, 0, 1)$ resonance of Eq.~\eqref{eq:resonance} are examined in Sec.~\ref{sec:dro_fold_11}, followed by the fold bifurcations near higher-order ratios at $(l, m, k) = (1, 0, 2)$ and $(l, m, k) = (1, 0, 3)$ in Sec.~\ref{sec:dro_higher}. Lastly, the period-doubling bifurcations at $(l, m, k) = (2, 2, -1)$ are discussed in Sec.~\ref{sec:dro_12}.

\subsection{ER3BP QPO Continuation of the DRO Family}
\label{sec:dro_family}

Recall the \acrshort{cr3bp} \acrshort{dro} family introduced in Sec.~\ref{sec:cr3bp}, with its geometry illustrated in Fig.~\ref{fig:cr3bp_family_overview}. Utilizing the numerical continuation procedure detailed in Sec.~\ref{sec:continuation}, the \acrshort{cr3bp} \acrshort{dros} are continued into their \acrshort{er3bp} \acrshort{qpo} counterparts. The continuation covers $414$ family members spanning periods $5.97$--$27.37$~d, each continued in eccentricity toward $e=0.055$. The \acrshort{dro} continuation behavior within the \acrshort{er3bp} is illustrated in Fig.~\ref{fig:dro_er3bp_continuation}, where only the converged tori are plotted so that the gaps remain visible. Note that no converged \acrshort{qpos} are supplied near the lower-order $p{:}q$ ($\nu_P{:}\nu_E$) commensurabilities (most notably $p{:}q=2{:}1$ near $13.66$~d); such commensurabilities are internal resonances for the torus rather than normal-internal ones and remain out of scope. Four normal-internal resonance ratios, i.e., $(l, m, k) = (1, 0, 1), (1, 0, 2), (1, 0, 3)$, and $(2, 2, -1)$, are included in Fig.~\ref{fig:dro_er3bp_continuation} and examined further in subsequent sections. Among these ratios, $l = 1$ results in visible continuation gaps for the \acrshort{qpos} in Fig.~\ref{fig:dro_er3bp_continuation}, whereas $(l, m, k) = (2, 2, -1)$ delivers a stability change through a period-doubling bifurcation but no visible gap (Fig.~\ref{fig:resonance_band_pd}).

While the \acrshort{qpos} effectively illustrate the general continuation behavior across the family, the continuation is prone to halting before reaching the true boundary (cf. Fig.~\ref{fig:fold_bifurcation}). Since the invariant curves are approximated by finite Fourier series, convergence is lost as their shape becomes complex \cite{park2025characterization}. Each continuation is terminated when (i) the violation of the invariance condition grows beyond a nondimensional value of $1$, (ii) the corrector fails to converge within a maximum of $50$ iterations, or (iii) the branch reverts to $e=0$ after a fold bifurcation. Terminations through (i) and (ii) are \emph{numerical} stopping points, rather than true dynamical boundaries, e.g., the saddle-node bifurcation in eccentricity. As such, the edges of the populated region in Fig.~\ref{fig:dro_er3bp_continuation} include locations where the continuation \emph{numerically} terminates. For this reason, each normal-internal resonance ratio is further characterized with nearby $p{:}q$ subharmonic \acrshort{pos} to more accurately track these dynamical boundaries in subsequent sections.

\begin{figure}[htbp]
  \centering
  \includegraphics[width=\textwidth]{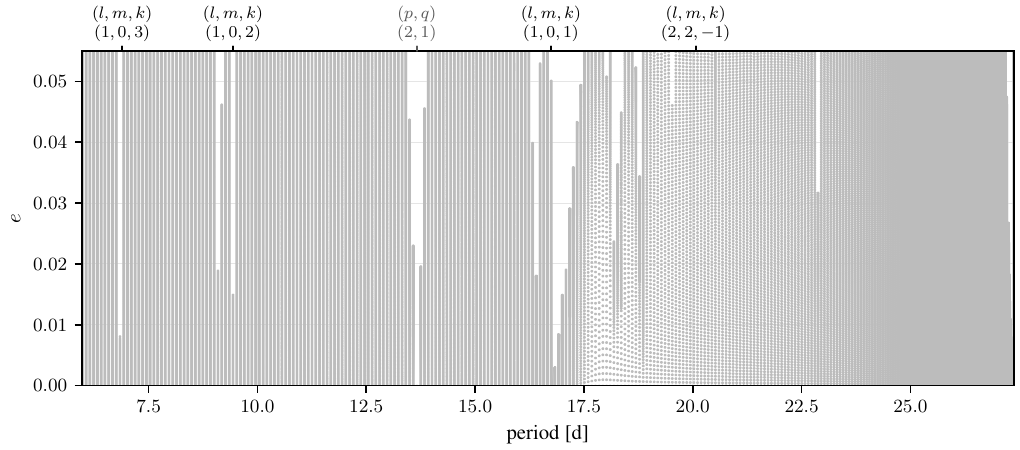}
  \caption{Continuation of the \acrshort{dro} family into the \acrshort{er3bp}; each point is a converged \acrshort{qpo}.}
  \label{fig:dro_er3bp_continuation}
\end{figure}

\subsection{Fold Bifurcations near $(l,m,k) = (1, 0, 1)$}
\label{sec:dro_fold_11}

The fold bifurcation near the resonance ratio $(l,m,k) = (1, 0, 1)$ is the focus of this section. Bifurcations are detailed in Sec.~\ref{sec:dro_wedge} and the phase space is illustrated via a grid search in Sec.~\ref{sec:dro_phase_11}.

\subsubsection{Resonance Existence Gap: One-Sided Wedge}
\label{sec:dro_wedge}

\begin{figure}[htbp]
  \centering
  \begin{minipage}[b]{0.52\textwidth}
    \centering
    \includegraphics[width=\linewidth]{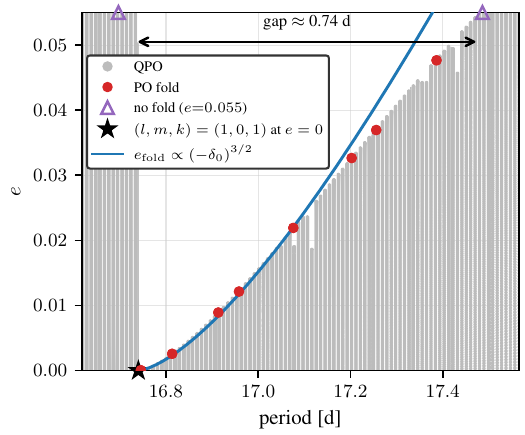}
    \captionof{figure}{A one-sided wedge near the $(l,m,k) = (1, 0, 1)$ resonance, a zoom of Fig.~\ref{fig:dro_er3bp_continuation}.}
    \label{fig:dro_fold_11}
  \end{minipage}\hfill
  \begin{minipage}[b]{0.45\textwidth}
    \centering
    {\footnotesize
    \setlength{\tabcolsep}{4pt}
    \renewcommand{\arraystretch}{1.55}
    \begin{tabular}{cccccc}
      \toprule
      \multirow{2}{*}{Period [d]} & \multirow{2}{*}{$p$} & \multirow{2}{*}{$q$} & \multirow{2}{*}{Fold $e$} & \multirow{2}{*}{Marker} & Color \\
       &  &  &  &  & (Fig.~\ref{fig:dro_phase_11}) \\
      \midrule
      16.697 & 18 & 11 & $>0.055$ & \nofoldmark & \textcolor[HTML]{000080}{$\blacksquare$} \\
      16.740 & N/A & N/A & $0$ & $\bigstar$ & \\
      16.746 & 31 & 19 & $5\times10^{-5}$ & \foldmark & \textcolor[HTML]{0000C4}{$\blacksquare$} \\
      16.813 & 13 & 8  & $0.0026$ & \foldmark & \textcolor[HTML]{0014FF}{$\blacksquare$} \\
      16.913 & 21 & 13 & $0.0090$ & \foldmark & \textcolor[HTML]{0098FF}{$\blacksquare$} \\
      16.958 & 29 & 18 & $0.0123$ & \foldmark & \textcolor[HTML]{00D0FF}{$\blacksquare$} \\
      17.076 & 8  & 5  & $0.0219$ & \foldmark & \textcolor[HTML]{6DFF8A}{$\blacksquare$} \\
      17.203 & 27 & 17 & $0.0326$ & \foldmark & \textcolor[HTML]{F1FC06}{$\blacksquare$} \\
      17.256 & 19 & 12 & $0.0371$ & \foldmark & \textcolor[HTML]{FFBD00}{$\blacksquare$} \\
      17.387 & 11 & 7  & $0.0478$ & \foldmark & \textcolor[HTML]{FF2200}{$\blacksquare$} \\
      17.486 & 25 & 16 & $>0.055$ & \nofoldmark & \textcolor[HTML]{800000}{$\blacksquare$} \\
      \bottomrule
    \end{tabular}}
    \captionof{table}{$p{:}q$ resonances near the ratio $(l,m,k) = (1, 0, 1)$ in Fig.~\ref{fig:dro_fold_11}, ordered by period.}
    \label{tab:dro_fold_11}
  \end{minipage}
\end{figure}

Bifurcation behaviors from the \acrshort{cr3bp} to the \acrshort{er3bp} are detailed in the vicinity of the $(l,m,k) = (1, 0, 1)$ resonance. A subset of the \acrshort{dro} family over periods $16.6$--$17.6$~d is illustrated in Fig.~\ref{fig:dro_fold_11}. This range contains the location of the resonance $(l,m,k) = (1, 0, 1)$ satisfied at $e = 0$, marked as \starmark. Within the period range, the periods are equally divided into $N=100$ points and each point is continued toward $e=0.055$ along the \acrshort{er3bp} \acrshort{qpo} continuations. The converged \acrshort{qpos} are plotted in gray within Fig.~\ref{fig:dro_fold_11}. Within the same period range, $10$ $p{:}q$ subharmonic ratios are investigated, supplying \acrshort{po} continuations. Along each \acrshort{po} continuation, if no fold bifurcation occurs, the target eccentricity at $e = 0.055$ is marked with \nofoldmark. In contrast, if a fold bifurcation occurs, the turning eccentricity is marked with \foldmark\footnote{Note that two counterparts exist for each $p{:}q$ ratio. For the ratios investigated, both counterparts demonstrate the same qualitative behavior (fold or no fold) and their folding eccentricities agree to within $\approx 10^{-5}$; both are marked in Fig.~\ref{fig:dro_fold_11} and are visually coincident.}. These qualitative behaviors are recorded in Fig.~\ref{fig:dro_fold_11}. The corresponding periods and the folding $e$ values are included in Table~\ref{tab:dro_fold_11}, ordered by increasing period.

The one-sided wedge structure is apparent in Fig.~\ref{fig:dro_fold_11}. Specifically, the wedge opens at \starmark, where the resonance condition is exactly met within the \acrshort{cr3bp} ($e = 0$). Then, the gap opens in the increasing period direction. The blue curve in Fig.~\ref{fig:dro_fold_11} overlays the prediction \cite{broer2003normal}: the wedge boundary follows $e_{\mathrm{fold}}\propto (-\delta_0)^{3/2}$ as previously discussed in Sec.~\ref{sec:gap}. The exponent is fixed a~priori by the harmonic order of $|k|$ (Eq.\eqref{eq:fold_scaling}); the coefficient of this power law is numerically fitted to the fold locations (\foldmark). A gap emerges with a width of $\approx 0.74$~d, where the continuation reverts to $e = 0$ before reaching the target eccentricity value of $e = 0.055$. Outside of this wedge-shaped gap, the continuation reaches the desired value ($e = 0.055$) without any fold for both the \acrshort{qpos} and subharmonic \acrshort{pos} (\nofoldmark{ }in Fig.~\ref{fig:dro_fold_11}).

\subsubsection{Phase Space beyond Fold Bifurcations: Illustration through Grid Search}
\label{sec:dro_phase_11}

Observing the dynamical boundaries formulated by the fold bifurcation near $(l,m,k) = (1,0,1)$ in Fig.~\ref{fig:dro_fold_11}, a natural question arises: what dynamical behaviors reside in the phase space \emph{beyond} the fold bifurcations? The global features of the phase space are further illustrated via a grid search. This approach supplements the continuation strategies in the current investigation, applied to the \acrshort{er3bp} counterparts of the \acrshort{cr3bp} \acrshort{pos}; the grid search is able to identify the center manifold surrounding the \acrshort{pos} via bounded trajectories over a finite horizon.

For the \acrshort{per3bp}, the phase space is five-dimensional, $(x, y, x', y', f)$. As the dimensionality is too high for an effective grid search, the current analysis is restricted to \emph{symmetric} configurations: the \acrshort{er3bp} \acrshort{po} continuations inherit the symmetry of the \acrshort{cr3bp} \acrshort{dros}, so the orbits of interest cross the $x$-axis perpendicularly. Enforcing that crossing, $y = x' = 0$, together with a fixed initial true anomaly $f = 0$ and an apsidal passage to the right of the Moon, $x > 1-\mu$,\footnote{Setting $f = \pi$ or placing the apse at $x < 1-\mu$ results in three additional maps. These alternatives supply qualitatively similar features to the default configuration and are omitted from the current analysis.} reduces the search to the 2D $(x, y')$ section, hereafter denoted as the \emph{right-apse} section. The grid divides this section into $101 \times 101$ equally spaced initial conditions over $x\in[1.18,1.28]$ and $y'\in[-0.585,-0.510]$ [nd]. Each initial condition is propagated to a maximum of $f_{\mathrm{max}} = 100\pi$ in true anomaly ($50$ sidereal lunar months). Each trajectory is then classified by its outcome: those that remain within the domain for the full $f_{\mathrm{max}}$ are labeled \emph{bounded}, and all others \emph{escaped}. Escape occurs either by exceeding a Moon-centered distance of $1.5$ [nd] or by entering an exclusion radius of $1.5\times10^{-2}$ [nd] about either primary, the latter avoiding the numerical difficulties associated with close passages. For the bounded trajectories, the frequency analysis (\acrshort{laskar} \cite{laskar1999introduction}) supplies the dominant frequency, identified as the orbital frequency $\nu_P$ (Sec.~\ref{sec:effective_stability} and Fig.~\ref{fig:spectrum}). The corresponding ``period'' $P = 2\pi/\nu_P$ is utilized with a slight abuse of notation, since the trajectories do not exactly repeat.

\begin{figure}[htbp]
  \centering
  \begin{subfigure}{0.49\textwidth}\centering
    \includegraphics[width=\linewidth]{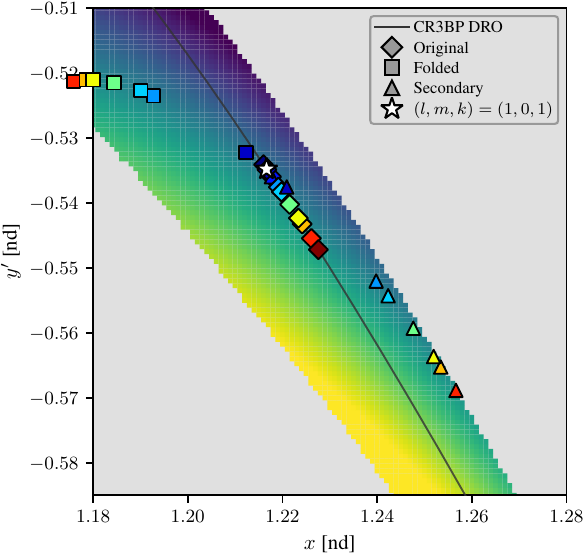}
    \caption{$e=0.000$ (bounded $33\%$).} \label{fig:dro_phase_11_1}
  \end{subfigure}\hfill
  \begin{subfigure}{0.49\textwidth}\centering
    \includegraphics[width=\linewidth]{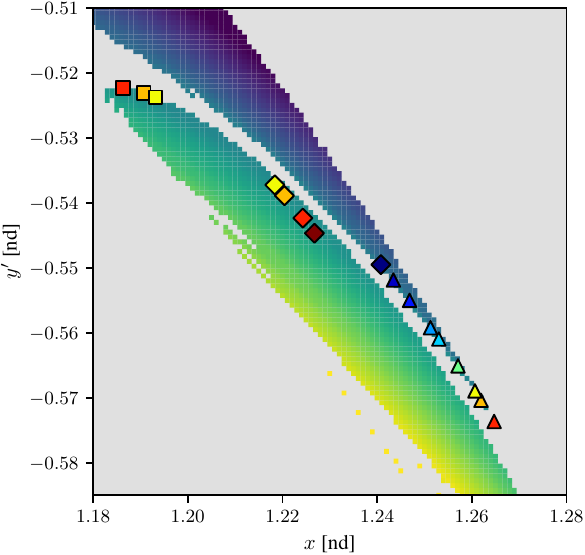}
    \caption{$e=0.022$ (bounded $24\%$).} \label{fig:dro_phase_11_2}
  \end{subfigure}
  \par\medskip
  \begin{subfigure}{0.49\textwidth}\centering
    \includegraphics[width=\linewidth]{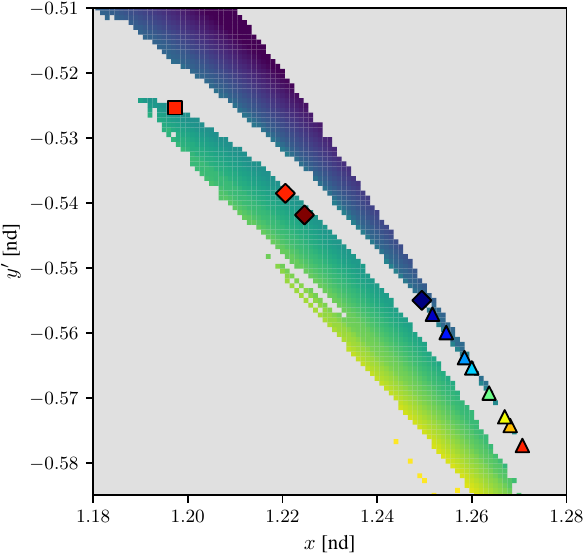}
    \caption{$e=0.038$ (bounded $19\%$).} \label{fig:dro_phase_11_3}
  \end{subfigure}\hfill
  \begin{subfigure}{0.49\textwidth}\centering
    \includegraphics[width=\linewidth]{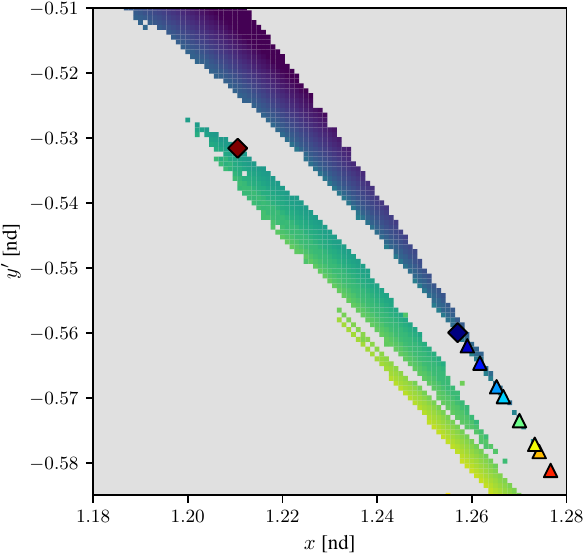}
    \caption{$e=0.055$ (bounded $15\%$).} \label{fig:dro_phase_11_4}
  \end{subfigure}
  \par\medskip
  \includegraphics[width=0.62\textwidth]{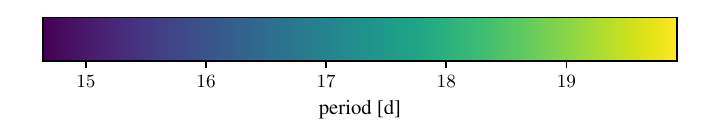}
  \caption{\acrshort{dro} family: phase-space illustration near the resonance ratio $(l,m,k) = (1, 0, 1)$ across specific eccentricity values; the colored markers indicate subharmonic $p{:}q$ ratios as listed in the last column of Table~\ref{tab:dro_fold_11}.}
  \label{fig:dro_phase_11}
\end{figure}

The phase space via the grid search is examined at four eccentricity levels in the four panels of Fig.~\ref{fig:dro_phase_11}. The evaluation at $e = 0$, the \acrshort{cr3bp}, is depicted in Fig.~\ref{fig:dro_phase_11_1}. The dark curve, labeled \acrshort{cr3bp} \acrshort{dro} in Fig.~\ref{fig:dro_phase_11_1}, depicts the location of the \acrshort{dro} family within the $x$-$y'$ space. The center manifold within the \acrshort{cr3bp}, i.e., the quasi-\acrshort{dros}, is apparent as the colored region of bounded trajectories surrounding the original family. The bounded trajectories account for $33\%$ within the \acrshort{cr3bp} over the constructed grid domain. On top of the colored region, the $10$ subharmonic $p{:}q$ \acrshort{pos} as identified in Table~\ref{tab:dro_fold_11} are plotted. The diamonds~(\origmark), squares~(\foldedmark), and triangles~(\secondarymark) denote the \acrshort{pos} along the original, folded, and secondary branches with the colors specified in the last column of Table~\ref{tab:dro_fold_11}\footnote{Note that the \acrshort{pos} along the original branches are located ``in between'' the other two, an expected behavior from Fig.~\ref{fig:fold_bifurcation} when examined at a fixed true anomaly, i.e., $f = 0$.}. The star~(\resmark) specifies the location where the resonance ratio $(l,m,k)=(1,0,1)$ is exactly satisfied within the \acrshort{cr3bp}. Three consecutive eccentricity values, at $e = 0.022$, $0.038$, and $0.055$, are examined in the other three panels (Figs.~\ref{fig:dro_phase_11_2}--\ref{fig:dro_phase_11_4}). The perturbation from the \acrshort{er3bp} is thereby examined over the grid within the $x$-$y'$ space. Gradually, the number of bounded trajectories decreases, as is apparent from the gray area smearing into the previously colored region. The percentage of bounded trajectories falls from $33\%$ to $15\%$ across the four panels ($33\%$, $24\%$, $19\%$, $15\%$). Effectively, the \acrshort{pos} along the original and folded branches annihilate each other as expected from the fold (saddle-node) bifurcations. After such bifurcations, only the \acrshort{po} along the secondary branch remains. Correspondingly, the region of the section occupied by the original and folded branch orbits is emptied of bounded cells once the fold bifurcations occur, signifying transport (unstable) behaviors.

\begin{figure}[htbp]
  \centering
  \begin{subfigure}{0.49\textwidth}\centering
    \includegraphics[width=\linewidth]{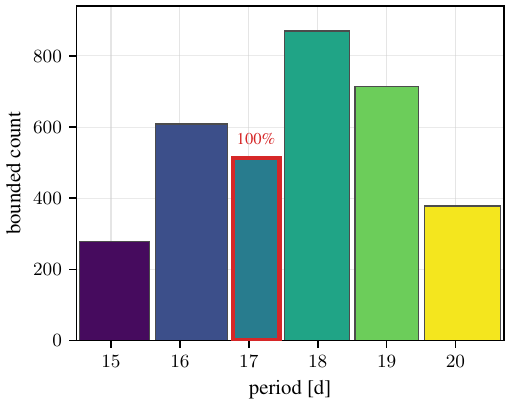}
    \caption{$e=0.000$.}
  \end{subfigure}\hfill
  \begin{subfigure}{0.49\textwidth}\centering
    \includegraphics[width=\linewidth]{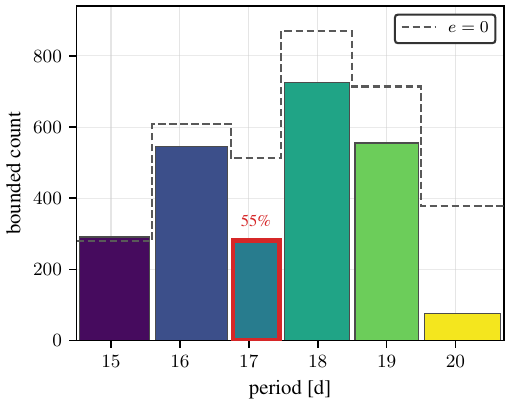}
    \caption{$e=0.022$.}
  \end{subfigure}
  \par\medskip
  \begin{subfigure}{0.49\textwidth}\centering
    \includegraphics[width=\linewidth]{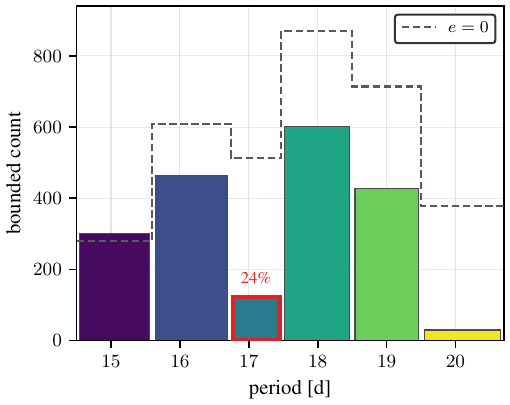}
    \caption{$e=0.038$.}
  \end{subfigure}\hfill
  \begin{subfigure}{0.49\textwidth}\centering
    \includegraphics[width=\linewidth]{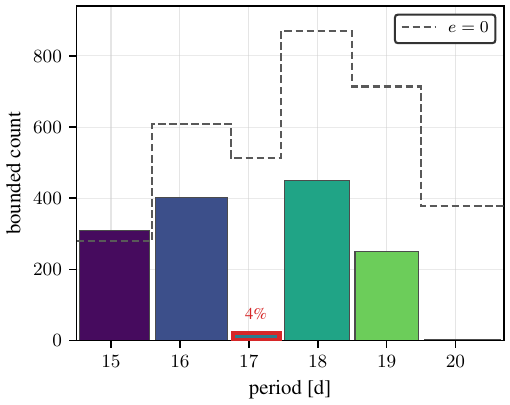}
    \caption{$e=0.055$.}
  \end{subfigure}
  \par\medskip
  \caption{Period histograms for the bounded grid cells from Fig.~\ref{fig:dro_phase_11} ($(l,m,k) = (1,0,1)$) across specific eccentricity values; the fold-band bin is outlined in red.}
  \label{fig:dro_phase_11_hist}
\end{figure}

An auxiliary analysis is supplied in Fig.~\ref{fig:dro_phase_11_hist}, where the bounded cells in each panel are binned by their extracted period ($P = 2\pi/\nu_P$); each bar colored by the mean period of its bin, on the same scale as Fig.~\ref{fig:dro_phase_11}. The bin spanning the fold band, i.e., $[16.74,17.47]$~d (the same interval as the gap annotated in Fig.~\ref{fig:dro_fold_11}), is nearly depleted as $e$ grows. The loss of bounded cells is concentrated in the period range involving the fold; the additional loss at higher periods (yellow bar) is associated with another resonance at $(l,m,k) = (2, 2, -1)$, further examined in Sec.~\ref{sec:dro_12}. As such, the phase space beyond the fold bifurcation is likely governed by transport behavior. The original branch terminates at the fold bifurcation, while the secondary branch remains (Fig.~\ref{fig:fold_bifurcation}). Whether additional \emph{broken} branches~\cite{sanaga2025unified} exist remains inconclusive; the search for such discontinuous branches is nontrivial in general. Further studies are warranted to pinpoint the origins of the added instabilities at higher eccentricity values and examine the existence of such branches in these gaps.

\subsection{Fold Bifurcations near $(l,m,k) = (1, 0, 2), (1, 0, 3)$}
\label{sec:dro_higher}

\begin{figure}[htbp]
  \centering
  \begin{minipage}[b]{0.52\textwidth}
    \centering
    \includegraphics[width=\linewidth]{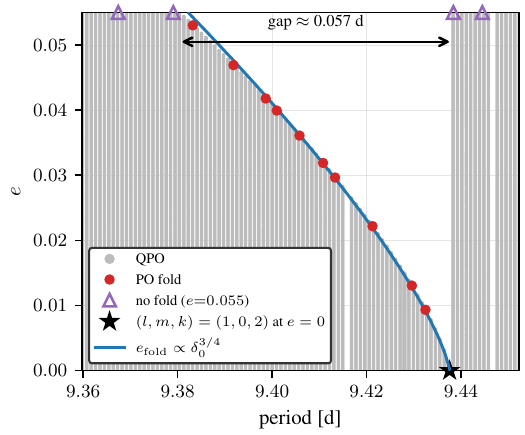}
    \captionof{figure}{A one-sided wedge near the $(l,m,k) = (1, 0, 2)$ resonance, a zoom of Fig.~\ref{fig:dro_er3bp_continuation}.}
    \label{fig:dro_fold_21}
  \end{minipage}\hfill
  \begin{minipage}[b]{0.45\textwidth}
    \centering
    {\footnotesize
    \setlength{\tabcolsep}{4pt}
    \renewcommand{\arraystretch}{1.3}
    \begin{tabular}{ccccc}
      \toprule
      Period [d] & $p$ & $q$ & Fold $e$ & Marker \\
      \midrule
      9.379 & 67  & 23 & $>0.055$ & \nofoldmark \\
      9.383 & 99  & 34 & $0.0530$ & \foldmark \\
      9.392 & 32  & 11 & $0.0469$ & \foldmark \\
      9.399 & 125 & 43 & $0.0418$ & \foldmark \\
      9.401 & 93  & 32 & $0.0400$ & \foldmark \\
      9.406 & 61  & 21 & $0.0361$ & \foldmark \\
      9.411 & 90  & 31 & $0.0319$ & \foldmark \\
      9.413 & 119 & 41 & $0.0297$ & \foldmark \\
      9.421 & 29  & 10 & $0.0222$ & \foldmark \\
      9.430 & 113 & 39 & $0.0131$ & \foldmark \\
      9.432 & 84  & 29 & $0.0094$ & \foldmark \\
      9.438 & N/A & N/A & $0$ & $\bigstar$ \\
      9.438 & 55  & 19 & $>0.055$ & \nofoldmark \\
      \bottomrule
    \end{tabular}}
    \captionof{table}{$p{:}q$ resonances near the ratio $(l,m,k) = (1, 0, 2)$ in Fig.~\ref{fig:dro_fold_21}, ordered by period.}
    \label{tab:dro_fold_21}
  \end{minipage}
\end{figure}

\begin{figure}[htbp]
  \centering
  \begin{minipage}[b]{0.52\textwidth}
    \centering
    \includegraphics[width=\linewidth]{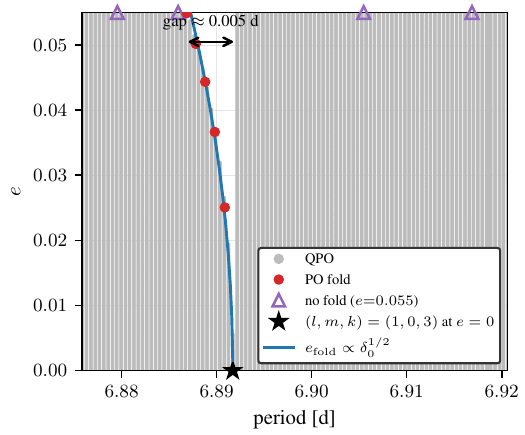}
    \captionof{figure}{A one-sided wedge near the $(l,m,k) = (1, 0, 3)$ resonance, a zoom of Fig.~\ref{fig:dro_er3bp_continuation}.}
    \label{fig:dro_fold_31}
  \end{minipage}\hfill
  \begin{minipage}[b]{0.45\textwidth}
    \centering
    {\footnotesize
    \setlength{\tabcolsep}{4pt}
    \renewcommand{\arraystretch}{2.0}
    \begin{tabular}{ccccc}
      \toprule
      Period [d] & $p$ & $q$ & Fold $e$ & Marker \\
      \midrule
      6.886 & 123 & 31 & $>0.055$ & \nofoldmark \\
      6.887 & 242 & 61 & $0.0549$ & \foldmark \\
      6.888 & 119 & 30 & $0.0502$ & \foldmark \\
      6.889 & 234 & 59 & $0.0443$ & \foldmark \\
      6.890 & 115 & 29 & $0.0366$ & \foldmark \\
      6.891 & 226 & 57 & $0.0251$ & \foldmark \\
      6.892 & N/A & N/A & $0$ & $\bigstar$ \\
      6.905 & 91  & 23 & $>0.055$ & \nofoldmark \\
      \bottomrule
    \end{tabular}}
    \captionof{table}{$p{:}q$ resonances near the ratio $(l,m,k) = (1, 0, 3)$ in Fig.~\ref{fig:dro_fold_31}, ordered by period.}
    \label{tab:dro_fold_31}
  \end{minipage}
\end{figure}

The fold bifurcations illustrated near the resonance ratio $(l,m,k) = (1, 0, 1)$ extend to resonance ratios with higher $|k|$ values at $(l,m,k) = (1, 0, 2)$ and $(l,m,k) = (1, 0, 3)$, located near $P\approx 9.438$~d and $P\approx 6.892$~d, respectively. As all three resonances share $(l,m) = (1, 0)$, they are specified only by the respective $k$ values in this section. As in Fig.~\ref{fig:dro_fold_11} and Table~\ref{tab:dro_fold_11}, the continuation behaviors and the examined subharmonic $p{:}q$ ratios are included in Fig.~\ref{fig:dro_fold_21} and Table~\ref{tab:dro_fold_21} ($k = 2$) as well as Fig.~\ref{fig:dro_fold_31} and Table~\ref{tab:dro_fold_31} ($k = 3$). The wedges narrow with the order $|k|$, following the boundary scaling from Eq.~\eqref{eq:fold_scaling}. As the widths of the gaps decrease, higher-order subharmonic $p{:}q$ ratios are required for a proper illustration; the fold band for $k = 2$ includes members up to $p=125$ (Table~\ref{tab:dro_fold_21}), while the $k = 3$ wedge is extremely thin, with only five very-high-order ratios ($p>110$) within $\approx0.005$~d of the tip folding below $e=0.055$ (Table~\ref{tab:dro_fold_31}). The wedges open toward the \emph{shorter} period, opposite to the $k = 1$ case. This direction is determined from the numerics rather than predicted a~priori in the current analysis (Sec.~\ref{sec:gap}). The phase space is not examined separately for the $k = 2$ and $k = 3$ cases, as the behavior is qualitatively identical to that of Sec.~\ref{sec:dro_phase_11}, albeit on a narrower wedge.

\subsection{Period-Doubling Bifurcations near $(l,m,k) = (2, 2, -1)$}
\label{sec:dro_12}

The $(l,m,k) = (2, 2, -1)$ resonance near $P\approx 20.064$~d is the focus of this section. In contrast to the previous cases with $l = 1$, ratios with $l = 2$ do not encounter fold bifurcations. Rather, the $l = 2$ ratios lead to a period-doubling bifurcation where the normal stability of the orbit changes along the continued branches. Analogs thus continue toward $e = 0.055$ near this resonance ratio, as indicated in Fig.~\ref{fig:dro_er3bp_continuation}. Note that the center-mode frequency $\nu_C$ (Fig.~\ref{fig:dro_family_nuC}) along the \acrshort{dro} family within the \acrshort{cr3bp} does not cross $1/2$; as such, a resonance ratio with $l = 2$ and $|k| = 1$ always involves a nonzero $m$ value, associated with the orbital frequency $\nu_P$. The bifurcation behaviors near the $(l,m,k) = (2, 2, -1)$ ratio are discussed in Sec.~\ref{sec:dro_12_nogap}, with the phase space further explored via grid search in Sec.~\ref{sec:dro_phase_12}.

\subsubsection{Resonance Stability Gap: Two-Sided Wedge}
\label{sec:dro_12_nogap}

\begin{figure}[htbp]
  \centering
  \begin{minipage}[b]{0.52\textwidth}
    \centering
    \includegraphics[width=\linewidth]{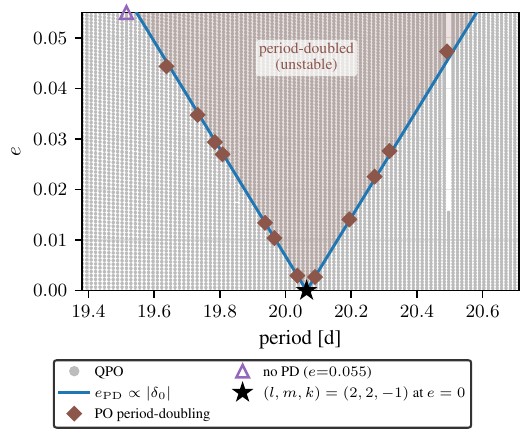}
    \captionof{figure}{A two-sided wedge near the $(l,m,k) = (2, 2, -1)$ resonance, a zoom of Fig.~\ref{fig:dro_er3bp_continuation}.}
    \label{fig:dro_pd_12}
  \end{minipage}\hfill
  \begin{minipage}[b]{0.45\textwidth}
    \centering
    {\footnotesize
    \setlength{\tabcolsep}{4pt}
    \renewcommand{\arraystretch}{1.2}
    \begin{tabular}{cccccc}
      \toprule
      \multirow{2}{*}{Period [d]} & \multirow{2}{*}{$p$} & \multirow{2}{*}{$q$} & \multirow{2}{*}{PD $e$} & \multirow{2}{*}{Marker} & Color \\
       &  &  &  &  & (Fig.~\ref{fig:dro_phase_12}) \\
      \midrule
      19.515 & 7  & 5  & $>0.055$ & \nofoldmark & \textcolor[HTML]{000080}{$\blacksquare$} \\
      19.637 & 32 & 23 & $0.0444$ & \pdmark & \\
      19.732 & 18 & 13 & $0.0348$ & \pdmark & \textcolor[HTML]{0060FF}{$\blacksquare$} \\
      19.785 & 29 & 21 & $0.0294$ & \pdmark & \\
      19.808 & 40 & 29 & $0.0270$ & \pdmark & \\
      19.937 & 37 & 27 & $0.0135$ & \pdmark & \\
      19.966 & 26 & 19 & $0.0105$ & \pdmark & \\
      20.036 & 15 & 11 & $0.0030$ & \pdmark & \textcolor[HTML]{97FF60}{$\blacksquare$} \\
      20.064 & N/A & N/A & $0$ & $\bigstar$ & \\
      20.089 & 34 & 25 & $0.0027$ & \pdmark & \\
      20.194 & 23 & 17 & $0.0142$ & \pdmark & \\
      20.271 & 31 & 23 & $0.0226$ & \pdmark & \\
      20.316 & 39 & 29 & $0.0276$ & \pdmark & \\
      20.491 & 4  & 3  & $0.0473$ & \pdmark & \textcolor[HTML]{800000}{$\blacksquare$} \\
      \bottomrule
    \end{tabular}}
    \captionof{table}{$p{:}q$ resonances near the ratio $(l,m,k) = (2, 2, -1)$ in Fig.~\ref{fig:dro_pd_12}, ordered by period.}
    \label{tab:dro_pd_12}
  \end{minipage}
\end{figure}

Orbit analogs within the \acrshort{er3bp} near the resonance ratio $(l,m,k) = (2,2,-1)$ are explored in Fig.~\ref{fig:dro_pd_12}. Gray dots indicate the \acrshort{qpo} counterparts that successfully continue to $e = 0.055$ (except for $P\approx 20.5$~d, close to the $p{:}q = 4{:}3$ gap). Multiple $p{:}q$ ratios are then investigated as subharmonic \acrshort{pos}; brown diamonds mark the eccentricity values where period-doubling bifurcations occur. These period-doubling boundaries roughly follow the prediction from \citet{broer2003normal} with $e \propto |\delta_0|$ (Eq.~\eqref{eq:pd_scaling}), forming a two-sided wedge in Fig.~\ref{fig:dro_pd_12}. Each subharmonic \acrshort{po} itself continues to $e = 0.055$ without folding; a diamond marks where the branch loses its normal stability, not where it terminates. Recall the specific bifurcation structures detailed in Fig.~\ref{fig:pd}, focusing on orbits near $P\approx 20.5$~d; the period-doubling bifurcation is thus a stability change along a continuous branch with a pair of eigenvalues passing $-1$ (Fig.~\ref{fig:pd}), not the annihilation of the branch.

\subsubsection{Phase Space near Period-Doubling Bifurcations: Illustration through Grid Search}
\label{sec:dro_phase_12}

\begin{figure}[htbp]
  \centering
  \begin{subfigure}{0.49\textwidth}\centering
    \includegraphics[width=\linewidth]{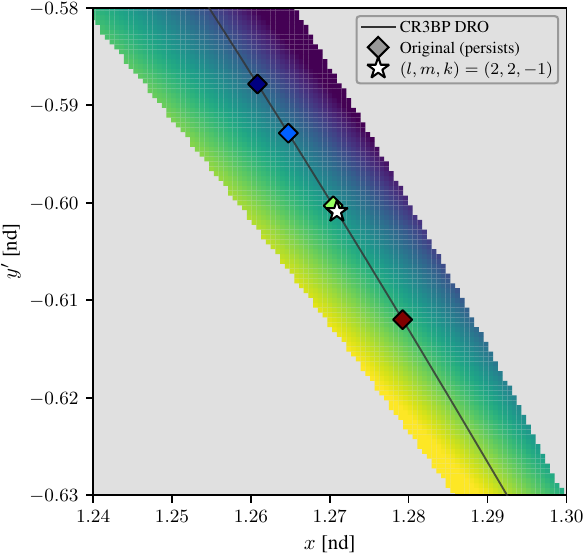}
    \caption{$e=0.000$ (bounded $34\%$).} \label{fig:dro_phase_12_1}
  \end{subfigure}\hfill
  \begin{subfigure}{0.49\textwidth}\centering
    \includegraphics[width=\linewidth]{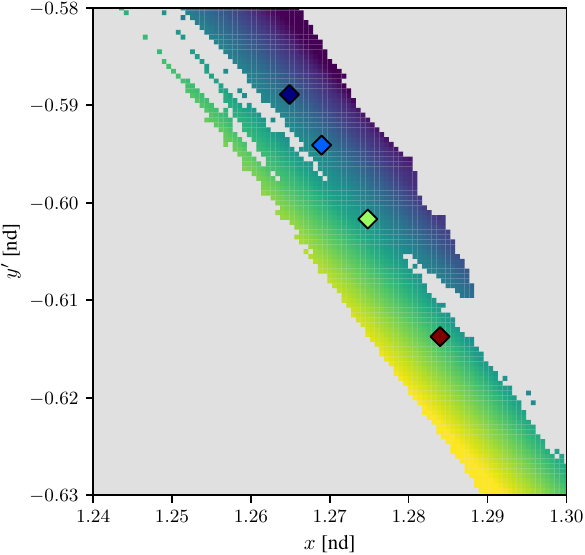}
    \caption{$e=0.022$ (bounded $25\%$).} \label{fig:dro_phase_12_2}
  \end{subfigure}
  \par\medskip
  \begin{subfigure}{0.49\textwidth}\centering
    \includegraphics[width=\linewidth]{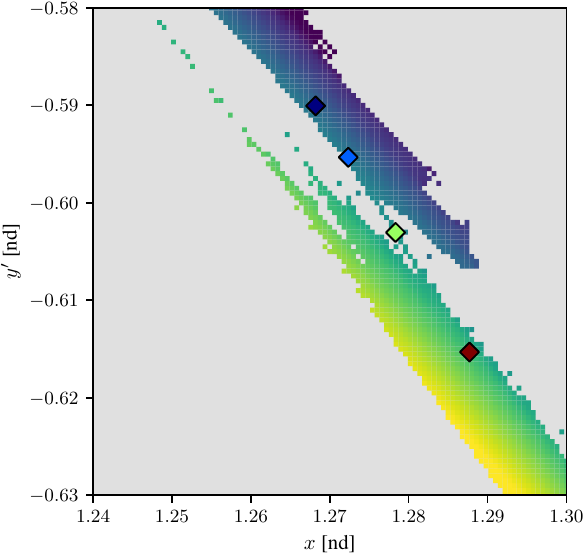}
    \caption{$e=0.038$ (bounded $17\%$).} \label{fig:dro_phase_12_3}
  \end{subfigure}\hfill
  \begin{subfigure}{0.49\textwidth}\centering
    \includegraphics[width=\linewidth]{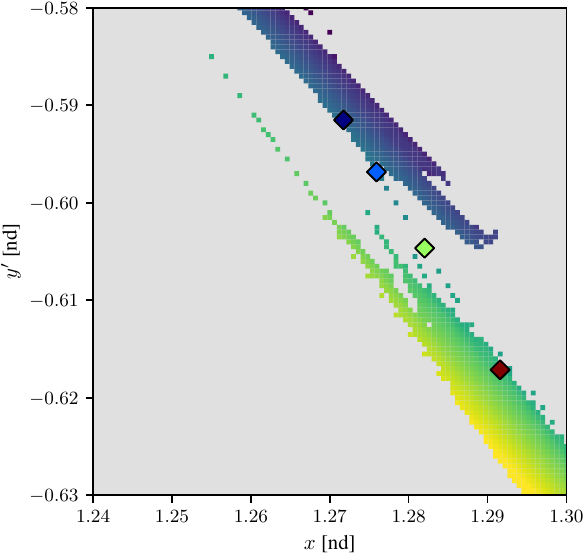}
    \caption{$e=0.055$ (bounded $12\%$).} \label{fig:dro_phase_12_4}
  \end{subfigure}
  \par\medskip
  \includegraphics[width=0.62\textwidth]{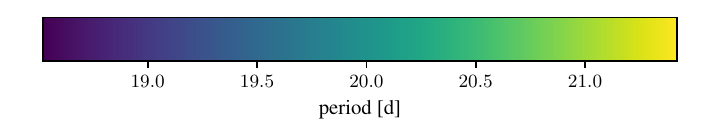}
  \caption{\acrshort{dro} family: phase-space illustration near the resonance ratio $(l,m,k) = (2, 2, -1)$ across specific eccentricity values; the colored markers indicate subharmonic $p{:}q$ ratios as listed in the last column of Table~\ref{tab:dro_pd_12}.}
  \label{fig:dro_phase_12}
\end{figure}

The phase space near the period-doubling bifurcation at $(l,m,k) = (2,2,-1)$ is investigated with a grid search approach similar to that in Sec.~\ref{sec:dro_phase_11}. The grid is a $101\times101$ array spanning $x\in[1.24,1.30]$ and $y'\in[-0.630,-0.580]$ at the same $f=0$ right-apse section. The phase space is examined at four eccentricity levels in the four panels of Fig.~\ref{fig:dro_phase_12}, in direct analogy with Fig.~\ref{fig:dro_phase_11}. The evaluation at $e = 0$, the \acrshort{cr3bp}, is depicted in Fig.~\ref{fig:dro_phase_12_1}: the dark curve locates the \acrshort{dro} family within the $x$-$y'$ space, and the surrounding colored region marks the bounded trajectories of the center manifold, accounting for $34\%$ of the grid domain. The colors again denote the ``period'' ($P = 2\pi/\nu_P$) extracted from each bounded trajectory, on the scale of the shared colorbar. The diamonds~(\origmark) locate the subharmonic \acrshort{pos} of Table~\ref{tab:dro_pd_12} on this section with the colors included in the last column of Table~\ref{tab:dro_pd_12}. The star~(\resmark) marks where $(l,m,k) = (2,2,-1)$ is exactly satisfied within the \acrshort{cr3bp}. The remaining panels (Figs.~\ref{fig:dro_phase_12_2}--\ref{fig:dro_phase_12_4}) are evaluated at $e = 0.022$, $0.038$, and $0.055$. With increasing $e$, the bounded region is progressively eroded and the bounded fraction falls from $34\%$ to $12\%$. In contrast to the fold case in Sec.~\ref{sec:dro_phase_11}, the subharmonic \acrshort{pos} persist to $e=0.055$ without folding (Sec.~\ref{sec:dro_12_nogap}); the four diamonds in Fig.~\ref{fig:dro_phase_12} exist at all eccentricity levels.

\begin{figure}[htbp]
  \centering
  \begin{subfigure}{0.49\textwidth}\centering
    \includegraphics[width=\linewidth]{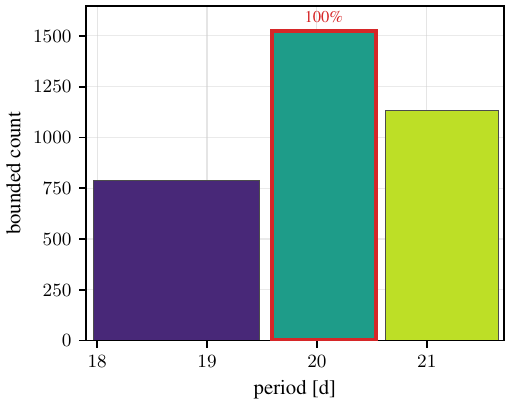}
    \caption{$e=0.000$.}
  \end{subfigure}\hfill
  \begin{subfigure}{0.49\textwidth}\centering
    \includegraphics[width=\linewidth]{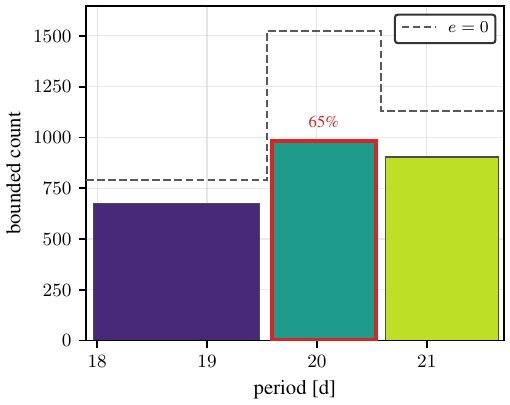}
    \caption{$e=0.022$.}
  \end{subfigure}
  \par\medskip
  \begin{subfigure}{0.49\textwidth}\centering
    \includegraphics[width=\linewidth]{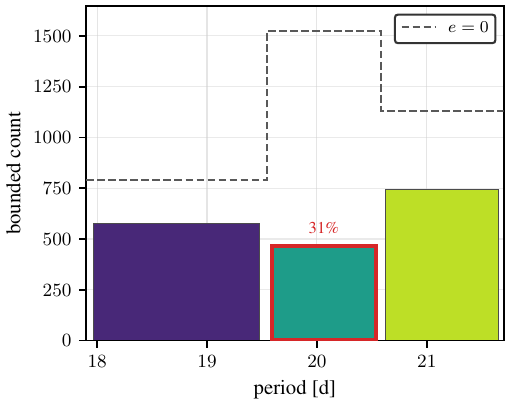}
    \caption{$e=0.038$.}
  \end{subfigure}\hfill
  \begin{subfigure}{0.49\textwidth}\centering
    \includegraphics[width=\linewidth]{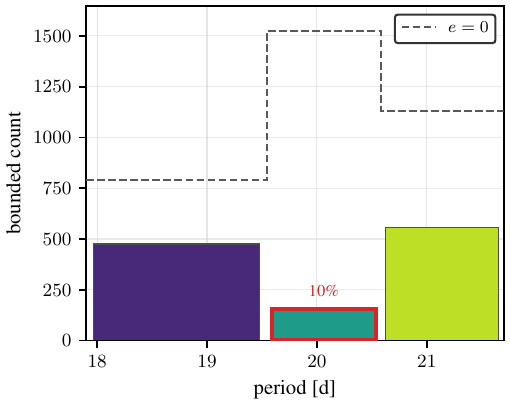}
    \caption{$e=0.055$.}
  \end{subfigure}
  \par\medskip
  \caption{Period histograms of the bounded grid cells from Fig.~\ref{fig:dro_phase_12} ($(l,m,k) = (2,2,-1)$) across specific eccentricity values; the period-doubling band bin is outlined in red.}
  \label{fig:dro_phase_12_hist}
\end{figure}

The histogram in Fig.~\ref{fig:dro_phase_12_hist} supplies more detailed statistics on the increased instability. As in Fig.~\ref{fig:dro_phase_11_hist}, the bounded cells for each panel in Fig.~\ref{fig:dro_phase_12} are binned by their extracted period; the red-outlined bin is the stability-gap band ($[19.55,20.58]$~d), the span from the prediction in Eq.~\eqref{eq:pd_scaling}. The gray dashed step in Fig.~\ref{fig:dro_phase_12_hist} repeats the $e=0$ distribution. As $e$ grows the stability-gap bin is depleted faster than its off-resonance neighbors, with the per-panel survival fraction relative to $e=0$ annotated in red. However, a substantial bounded population persists to $e=0.055$ ($10\%$) within this stability gap (compared to $4\%$ in Fig.~\ref{fig:dro_phase_11_hist}). Two explanations are possible: (1) the original branch after the period-doubling bifurcation is only moderately unstable, requiring a longer time (currently set to $100\pi$ in true anomaly) to escape; (2) the period-doubled branch (e.g., Fig.~\ref{fig:pd}) remains stable and supplies bounded trajectories in the grid domain. A quantitative assessment of these mechanisms is out of scope for this investigation. It is sufficient to conclude that a resonance ratio with $l = 2$ introduces a stability gap within the phase space: the original orbits persist, but the period-doubling bifurcations destabilize them and the surrounding tori.

\section{Case Study 2: L$_2$ Halo Family}
\label{sec:halo}

The L$_2$ halo family serves as an extended case to examine the normal-internal resonances. The stability structure of the family within the \acrshort{cr3bp} is reviewed in Sec.~\ref{sec:halo_family}. The \acrshort{er3bp} continuation results are discussed in Sec.~\ref{sec:halo_ratios}, followed by the phase-space exploration with a grid search in Sec.~\ref{sec:halo_phase}.

\subsection{L$_2$ Halo Family in the \texorpdfstring{\acrshort{cr3bp}}{CR3BP} and Two Center Modes}
\label{sec:halo_family}

The L$_2$ halo orbits within the \acrshort{cr3bp} are a family of spatial \acrshort{pos}. The orbital geometries are plotted in Fig.~\ref{fig:halo_family_xyz} within the rotating frame, colored by period. The depicted members are a subset of the family, spanning $P \in [6,\,14]$~d. Since the halos are spatial \acrshort{pos}, the monodromy matrix of each member admits two nontrivial eigenvalue pairs. These pairs are illustrated for a smaller subset of the family within a period range of $P \in [8.4,\,11.1]$~d in Fig.~\ref{fig:halo_family_nuC}. This range is identified in prior work~\cite{park2025characterization} as where fold bifurcations proliferate from the \acrshort{cr3bp} to the \acrshort{er3bp}; the current analysis revisits it with the normal-internal resonance framework. The two center-mode frequencies $\nu_{C1}$ and $\nu_{C2}$ are plotted against the orbital period in Fig.~\ref{fig:halo_family_nuC} as blue and red solid lines, respectively; each curve is drawn only over the periods where the corresponding pair is elliptic. The per-orbit effective winding angle $\Psi$ is also illustrated on the right axis with dashed lines; both modes are associated with a Krein signature of $\kappa = +1$, i.e., $\Psi = \psi$ (cf. Sec.~\ref{sec:center_manifold}). A subset of this range, $P \in [9.43,\,10.36]$~d, is where both nontrivial pairs are simultaneously elliptic, marked by the shaded band within Fig.~\ref{fig:halo_family_nuC}. Orbits in this range are plotted in thicker lines in Fig.~\ref{fig:halo_family_xyz}. This region is denoted as CxCxT (Center, Center, Trivial)\footnote{The effective stability of this CxCxT region in the L$_2$ halo family is investigated by \citet{gimeno2026effective} within the \acrshort{cr3bp}; these center modes are, however, what destabilize the halos under perturbation through the normal-internal resonance, a remark also made in \citet{gimeno2026effective}.}, whereas regions where only one center mode exists are termed SxCxT (Saddle, Center, Trivial).

\begin{figure}[htpb]
  \centering
  \begin{subfigure}{0.49\textwidth}
    \centering
    \includegraphics[width=\linewidth]{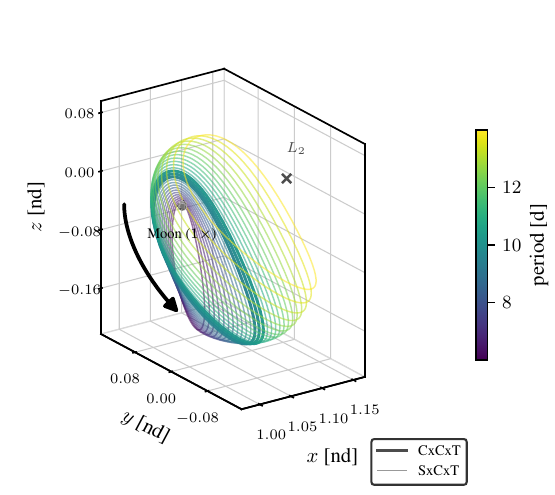}
    \caption{Orbital geometry over $P \in [6, 14]$~d, colored by period.}
    \label{fig:halo_family_xyz}
  \end{subfigure}
  \hfill
  \begin{subfigure}{0.49\textwidth}
    \centering
    \includegraphics[width=\linewidth]{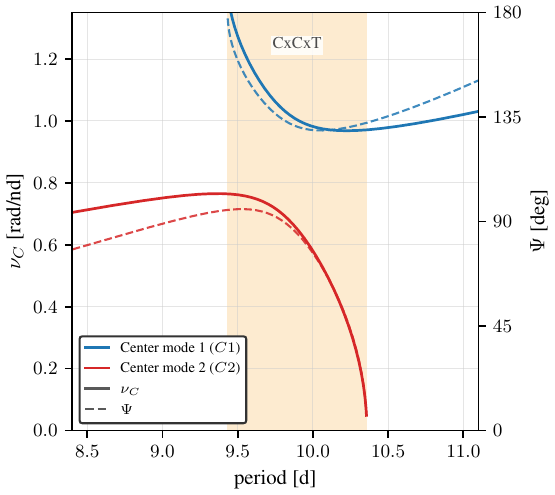}
    \caption{Center-mode frequencies within $P \in [8.4,\,11.1]$~d.}
    \label{fig:halo_family_nuC}
  \end{subfigure}
  \caption{The Earth-Moon L$_2$ southern halo family in the \acrshort{cr3bp}.}
  \label{fig:halo_family}
\end{figure}

\subsection{L$_2$ Halos in the \texorpdfstring{\acrshort{er3bp}}{ER3BP}: Various Resonance Ratios and Existence Gaps}
\label{sec:halo_ratios}

The evolution of the \acrshort{cr3bp} L$_2$ halo family into the \acrshort{er3bp} supplies complex behaviors in the period range depicted in Fig.~\ref{fig:halo_family_nuC}~\cite{park2025characterization}. The halo family in the \acrshort{er3bp} is illustrated in Fig.~\ref{fig:halo_resonance_overlay} as a function of period and eccentricity. The gray background is the \acrshort{qpo} continuation results (adapted from \citet{park2025characterization}), and the shaded band marks the CxCxT range $P \in [9.43,\,10.36]$~d in Fig.~\ref{fig:halo_family_nuC}. Toward both ends of the period range, the continuation typically reaches the target value of $e = 0.055$, whereas in the interior of the range the continuation faces challenges as it often hits fold bifurcations \cite{park2025characterization}. The dashed lines in Fig.~\ref{fig:halo_resonance_overlay} depict the locations within the \acrshort{cr3bp} where the normal-internal resonance ratios in Eq.~\eqref{eq:resonance} are exactly met while fixing $l = 1$. Ranges of $m$ and $k$ are explored with $|m| \leq 7$ and $|k| \leq 7$\footnote{Where several $(m,k)$ combinations fall within $0.004$~d of one another, only the lowest $|k|$ is retained.}. The period, center mode (either $C1$ or $C2$ from Fig.~\ref{fig:halo_family_nuC}), and the $(l,m,k)$ values are included in Table~\ref{tab:halo_resonance}. The line colors are determined from the forcing harmonic $|k|$. The one-sided wedge structures in the eccentricity continuation appear in the vicinity of several vertical lines located at the exact resonance ratio, resembling Fig.~\ref{fig:dro_fold_11}. A key difference between the halo continuation (Fig.~\ref{fig:halo_resonance_overlay}) and the \acrshort{dro} results (Fig.~\ref{fig:dro_er3bp_continuation}) is that the wedge-like structures overlap with each other. For example, in Fig.~\ref{fig:halo_resonance_overlay}, a wedge opens toward shorter periods from the $|k| = 1$ line ($P \approx 9.91$~d) and ``reinitiates'' at another resonance ratio ($|k| = 4$, $P \approx 9.61$~d), in contrast to the simpler behavior for the \acrshort{dro}, e.g., Fig.~\ref{fig:dro_fold_11}. One factor behind this behavior is that a subset of the halo family allows two distinct center modes, thereby yielding two normal-internal resonance channels and a richer set of crossings. Also possible, though not established here, is that the wedges may open more gradually, rendering a wider range of periods susceptible to folds and therefore prone to overlap. The global picture in Fig.~\ref{fig:halo_resonance_overlay} rests on the \acrshort{qpo} continuation alone; a detailed bifurcation analysis tracking $p{:}q$ subharmonic \acrshort{pos} is left for future work (it is partly explored in \citet{park2025characterization}). The proximity of several ridges in the continuation to the normal-internal resonance locations suggests that these resonance ratios serve as candidate predictions for the onset of the fold bifurcations and the potential destruction of well-defined analogs under the perturbation. Another possibility that is not explored in the current analysis is the coupling between the two center modes, i.e., extending from $l\nu_C $ in Eq.~\eqref{eq:resonance} to $\vec{l}\cdot \vec{\nu}_C$ when two distinct center modes exist and participate in the normal-internal resonance simultaneously.

\begin{figure}[htpb]
  \centering
  \includegraphics[width=\textwidth]{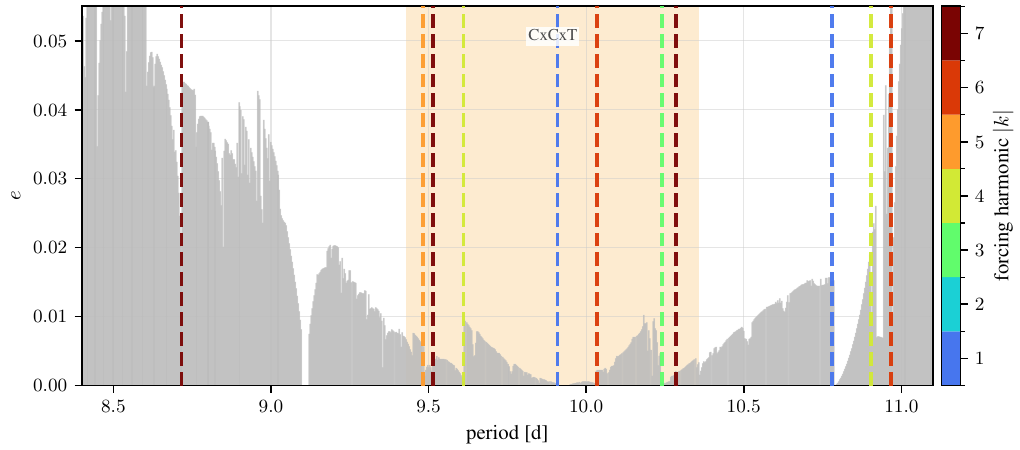}
  \caption{Continuation of the L$_2$ halo family into the \acrshort{er3bp}, within $P \in [8.4,\,11.1]$~d; each gray column is one \acrshort{qpo} continuation branch, its height the highest converged eccentricity; dashed lines are drawn at the resonance ratios included in Table~\ref{tab:halo_resonance}, and the shaded band marks the CxCxT range.}
  \label{fig:halo_resonance_overlay}
\end{figure}

\definecolor{kcol1}{HTML}{4776EE}
\definecolor{kcol2}{HTML}{1BD0D5}
\definecolor{kcol3}{HTML}{61FC6C}
\definecolor{kcol4}{HTML}{D2E935}
\definecolor{kcol5}{HTML}{FE9B2D}
\definecolor{kcol6}{HTML}{DA3907}
\definecolor{kcol7}{HTML}{7A0403}
\newcommand{\kline}[1]{\tikz[baseline=-0.55ex]{\draw[#1, line width=1.3pt, dash pattern=on 3pt off 2pt] (0,0)--(1.25em,0);}}
\begin{table}[htbp]
  \centering
  \caption{Normal-internal resonance lines drawn in Fig.~\ref{fig:halo_resonance_overlay}, ordered by period; ratios with $l=1$, $|m| \leq 7$, $|k| \leq 7$ are investigated.}
  \label{tab:halo_resonance}
  \begin{tabular}{ccccc}
    \toprule
    Period [d] & Line (Fig.~\ref{fig:halo_resonance_overlay}) & Mode & $(l,m,k)$ & $|k|$ \\
    \midrule
    $8.72$ & \kline{kcol7} & $C2$ & $(+1,\,-2,\,+7)$ & $7$ \\
    $9.48$ & \kline{kcol5} & $C2$ & $(+1,\,+2,\,-5)$ & $5$ \\
    $9.51$ & \kline{kcol7} & $C1$ & $(+1,\,-2,\,+7)$ & $7$ \\
    $9.61$ & \kline{kcol4} & $C1$ & $(+1,\,-1,\,+4)$ & $4$ \\
    $9.91$ & \kline{kcol1} & $C1$ & $(+1,\,+0,\,+1)$ & $1$ \\
    $10.03$ & \kline{kcol6} & $C2$ & $(+1,\,-2,\,+6)$ & $6$ \\
    $10.24$ & \kline{kcol3} & $C2$ & $(+1,\,-1,\,+3)$ & $3$ \\
    $10.29$ & \kline{kcol7} & $C1$ & $(+1,\,+3,\,-7)$ & $7$ \\
    $10.78$ & \kline{kcol1} & $C1$ & $(+1,\,+0,\,+1)$ & $1$ \\
    $10.90$ & \kline{kcol4} & $C1$ & $(+1,\,+2,\,-4)$ & $4$ \\
    $10.97$ & \kline{kcol6} & $C1$ & $(+1,\,-2,\,+6)$ & $6$ \\
    \bottomrule
  \end{tabular}
\end{table}

\subsection{Phase Space beyond the Resonance Gaps: Illustration through Grid Search}
\label{sec:halo_phase}

\begin{figure}[tp]
  \centering
  \begin{subfigure}{0.49\textwidth}
    \centering
    \includegraphics[width=\linewidth]{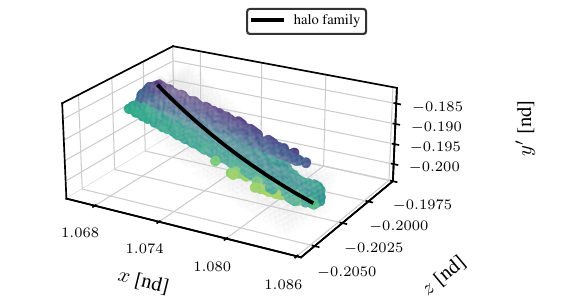}
    \caption{$e=0$ (bounded $10.82\%$).}
    \label{fig:halo_phase_e0}
  \end{subfigure}
  \hfill
  \begin{subfigure}{0.49\textwidth}
    \centering
    \includegraphics[width=\linewidth]{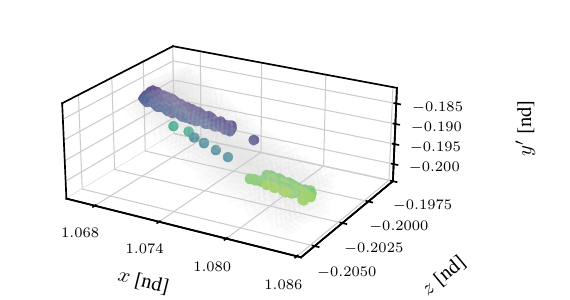}
    \caption{$e=0.0022$ (bounded $0.96\%$).}
    \label{fig:halo_phase_e0022}
  \end{subfigure}

  \vspace{0.3em}

  \begin{subfigure}{0.49\textwidth}
    \centering
    \includegraphics[width=\linewidth]{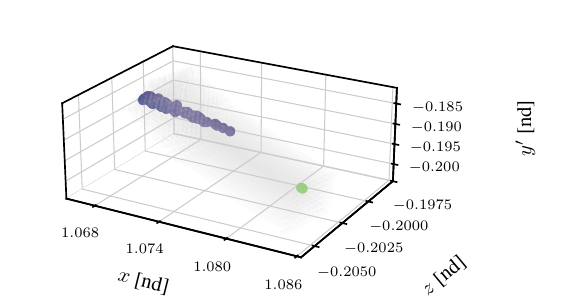}
    \caption{$e=0.0044$ (bounded $0.14\%$).}
    \label{fig:halo_phase_e0044}
  \end{subfigure}
  \hfill
  \begin{subfigure}{0.49\textwidth}
    \centering
    \includegraphics[width=\linewidth]{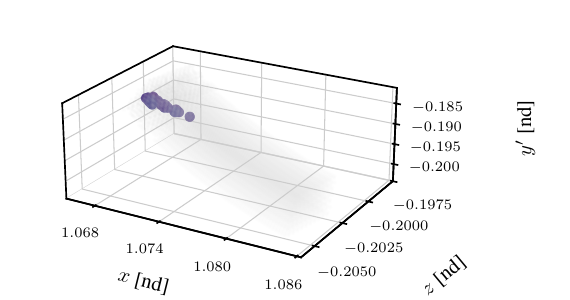}
    \caption{$e=0.0055$ (bounded $0.05\%$).}
    \label{fig:halo_phase_e0055}
  \end{subfigure}

  \vspace{0.3em}

  \begin{subfigure}{0.49\textwidth}
    \centering
    \includegraphics[width=\linewidth]{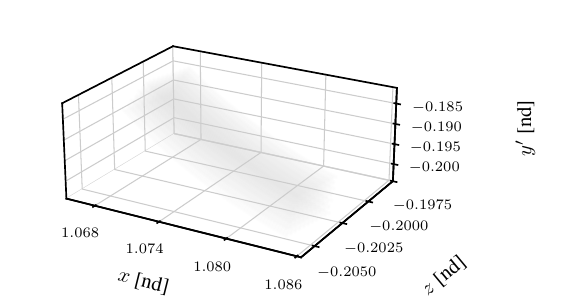}
    \caption{$e=0.055$ (bounded $0.00\%$).}
    \label{fig:halo_phase_e0550}
  \end{subfigure}

  \vspace{0.4em}

  \includegraphics[width=0.5\textwidth]{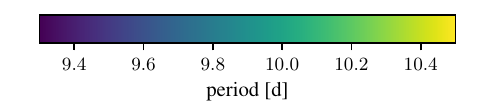}

  \caption{L$_2$ halo family: phase-space illustration near the CxCxT band in Fig.~\ref{fig:halo_resonance_overlay}.}
  \label{fig:halo_phase_xzy}
\end{figure}

Similar to the \acrshort{dro} family (Sec.~\ref{sec:dro_phase_11}), the phase space surrounding the halo existence gaps in Fig.~\ref{fig:halo_resonance_overlay} is further explored with a grid search. Halo orbits are spatial, so the symmetry-reduced section carries one dimension more than its \acrshort{dro} counterpart. Enforcing the perpendicular crossing $y = x' = z' = 0$ at a fixed true anomaly $f = 0$ leaves the 3D section $(x, z, y')$, as opposed to the 2D $(x, y')$ section of Sec.~\ref{sec:dro_phase_11}. A uniform Cartesian grid over the added dimension is inefficient; the bounded trajectories occupy only a thin neighborhood along the \acrshort{cr3bp} halo family, so the overwhelming majority of the cells of such a uniform grid are wasted. The grid is therefore formulated to align with the family itself. Within the symmetric section, the \acrshort{cr3bp} halo family over $P \in [9.40,\,10.40]$~d traces a curve $C(\sigma)$, parameterized by arclength $\sigma$ and monotone in period. This range of period values is focused on the CxCxT band in Fig.~\ref{fig:halo_resonance_overlay}. The curve is nearly planar; a singular value decomposition of its section coordinates supplies the normal $\hat{n}_{\mathrm{out}}$ to that plane, held constant along the family, and the second transverse direction follows from $\hat{n}_{\mathrm{in}}(\sigma) = \hat{t}(\sigma) \times \hat{n}_{\mathrm{out}}$ with $\hat{t}$ the unit tangent to the family direction. Initial conditions are generated as $\mathrm{IC}(\sigma, a, b) = C(\sigma) + a\,\hat{n}_{\mathrm{in}}(\sigma) + b\,\hat{n}_{\mathrm{out}}$, that is, a tube of rectangular cross-section wrapped around the family. The arclength $\sigma$ is sampled at $141$ locations, and the nondimensional transverse half-widths are set to $a = \pm 0.0015$ ($\hat{n}_{\mathrm{in}}$, $21$ samples) and $b = \pm 0.0040$ ($\hat{n}_{\mathrm{out}}$, $21$ samples), each roughly twice the width of the bounded band located in a preliminary coarse scan. The resulting $141 \times 21 \times 21 = 62{,}181$ cells more effectively examine the phase space compared to a uniform Cartesian grid. The sampled region is plotted in gray throughout the five panels within Fig.~\ref{fig:halo_phase_xzy}.

Each cell is propagated under the classification and horizon of Sec.~\ref{sec:dro_phase_11}: trajectories that remain within the domain for the full $f_{\mathrm{max}} = 100\pi$ in true anomaly are labeled \emph{bounded}, and all others \emph{escaped}. For the bounded cells the frequency analysis supplies the dominant orbital frequency $\nu_P$, and the corresponding $P = 2\pi/\nu_P$ is again reported as a ``period'' with the same abuse of notation adopted in Sec.~\ref{sec:dro_phase_11}, as these trajectories generally do not repeat their geometries. The sweep is evaluated at $e = 0$, $0.0022$, $0.0044$, $0.0055$, and $0.055$. The first four $e$ values sample only the leading tenth of the physically realized eccentricity range, a magnification demanded by the speed of the destruction of bounded trajectories for the L$_2$ halo family. The fifth $e$ value reaches the desired \acrshort{er3bp} at $0.055$.

The grid points at $e = 0$ are evaluated in Fig.~\ref{fig:halo_phase_e0}. The black curve locates the halo family within the $(x, z, y')$ section, and the colored cells are the bounded trajectories, signifying a center manifold near the halo family. The colors represent the period, following the scale of the colorbar in Fig.~\ref{fig:halo_phase_xzy}. The faint gray cloud collects the escaped cells; gray and colored cells together outline the constructed grid domain, so that every fraction quoted below is taken over those $62{,}181$ cells. Bounded cells represent $10.82\%$ of the domain at $e = 0$. As the eccentricity grows, the evaluation is repeated in the remaining panels (Figs.~\ref{fig:halo_phase_e0022}--\ref{fig:halo_phase_e0550}). The bounded fraction falls to $0.96\%$, $0.14\%$, and $0.05\%$ across the magnified interval, and not a single cell survives at $e = 0.055$ within the sampled neighborhood of the \acrshort{cr3bp} family. The searched domain is thus emptied within roughly a tenth of the physical forcing amplitude, an erosion far more abrupt than the gradual decline observed for the \acrshort{dro} in Fig.~\ref{fig:dro_phase_11}, and consistent with the continuation of \acrshort{qpos} along with the normal-internal resonance ratios identified in Fig.~\ref{fig:halo_resonance_overlay}.

\section{Discussion}
\label{sec:discussion}

The preceding sections isolate the resonance mechanism and trace its consequences along the \acrshort{dro} and the L$_2$ halo families; the broader implications are examined in this section. The genericity of the mechanism within the restricted, point-mass multi-body regime is discussed in Sec.~\ref{sec:generality}. The implications for the transition of the \acrshort{cr3bp} orbits into higher-fidelity models in the context of spaceflight are addressed in Sec.~\ref{sec:transition}. Lastly, the questions left open by the current analysis are outlined in Sec.~\ref{sec:limitations}, along with the corresponding directions for future work.

\subsection{Genericity of the Normal-Internal Resonance within the Multi-Body Regime}
\label{sec:generality}

The normal-internal resonance mechanism generally requires two ingredients: (i) a forcing frequency from a perturbation, and (ii) a center eigenvalue pair in the monodromy matrix of the unperturbed \acrshort{cr3bp} \acrshort{po}, that altogether satisfy Eq.~\eqref{eq:resonance}. As such, the resonance behaviors generalize to various perturbations besides the Earth-Moon eccentricity, to multiple orbital families beyond the currently discussed \acrshort{dro} and L$_2$ halo, and to other multi-body systems altogether.

Even under the single forcing frequency of the \acrshort{er3bp}, while $l$ determines the \emph{type} of the resonance event, e.g., fold for $l = 1$, multiplicity in $m, k$ (harmonics of the orbital and forcing frequencies) generates multiple locations along the same family where resonances occur, e.g., Fig.~\ref{fig:halo_resonance_overlay}. The number of normal-internal resonances further expands once additional forcing frequencies are admitted. Within the context of the Earth-Moon system, a \acrshort{hfem} that incorporates the point-mass ephemerides of the Sun, Earth, and Moon may be approximated as a quasi-periodic extension of the Earth-Moon \acrshort{cr3bp}, governed by a small number of dominant forcing frequencies (five, in the decomposition of \citet{gomez2002solar}). While the currently investigated \acrshort{er3bp} only approximates one of the frequencies\footnote{The \acrshort{er3bp} introduces the lunar sidereal frequency that approximates, but does not coincide with, the anomalistic frequency (cf. \citet{park2024assessment} as well as \citet{sanaga2025unified}).}, these other frequencies generate more normal-internal resonance opportunities; the term $k\nu_E$ in Eq.~\eqref{eq:resonance} expands to $\vec{k}\cdot \vec{\nu}_F$, where the vector $\vec{\nu}_F$ collects the $N_F$ forcing frequencies. Accordingly, the number of resonances increases. Analysis from \citet{park2025frequencyhierarchy, park2025numerical} establishes multiple modeling options to progressively increase the number of frequencies within the model, from the \acrshort{cr3bp} ($N_F = 0$) to the \acrshort{hfem} ($N_F$ of order five). Then, these intermediate routes offer systematic channels to examine the impact of \acrshort{hfem} perturbations on the \acrshort{cr3bp} structures. For example, periodic extensions ($N_F = 1$) that include the solar gravity are realized through the \acrfull{bcr4bp}, \acrfull{qbcp}, and \acrshort{hr4bp}; these models are expected to exhibit resonance-induced gap behaviors at different locations compared to the currently explored \acrshort{er3bp}. In addition, two- or more-frequency models, e.g., \acrfull{qhr4bps}~\cite{park2025frequencyhierarchy}, supply dynamical models where normal-internal resonances may be evaluated with multiple forcing frequencies.

While evaluated for two sample orbital structures, i.e., \acrshort{dro} and L$_2$ halo families, the resonance mechanism impacts all structures that admit a center manifold within the \acrshort{cr3bp}. Many structures within the \acrshort{cr3bp} do admit a center manifold \cite{grebow2006generating}, including, but not limited to, L$_1$ halo, L$_{1,2}$ vertical and axial families. Conversely, \acrshort{po} structures without a center manifold are expected to be free from the normal-internal resonance gaps. Notable examples include the L$_1$ and L$_2$ Lyapunov families in the \acrshort{pcr3bp} as examined in \citet{singh2026leveraging} that seemingly reach $e = 0.055$ without normal-internal resonance gaps. However, these planar structures may admit a center manifold in the out-of-plane ($z$) direction; the absence of the gaps is, accordingly, a statement within the planar dynamics. The same restriction applies to the \acrshort{dro} family, investigated here within the planar dynamics. The \acrshort{dro} family within the spatial \acrshort{cr3bp} admits one more center-mode frequency that enriches the normal-internal resonance structure. The genericity of the mechanism therefore rests not only on the prevalence of the center manifold within the \acrshort{cr3bp}, but also on the possibility of two distinct center modes within a single family, each able to reach the commensurability independently or in a coupled fashion.

The mechanism is highlighted within the Earth-Moon system, yet the behaviors likely persist in different systems. \citet{park2025characterization} report the same proliferation of fold bifurcations for L$_2$ halos with different mass ratio $\mu$ that tracks the Sun-Jupiter as well as Pluto-Charon systems; the current framework suggests that these events are $l = 1$ resonances, consistent with the generality of the resonance gap mechanism.

\subsection{Transition to Higher-Fidelity Models: Implications for Trajectory Design and Analysis}
\label{sec:transition}

While many \acrshort{cr3bp} \acrshort{pos} are attractive destinations for science and engineering pursuits owing to their repeating geometries and stability properties \cite{zimovan2020near, guzzetti2016rapid}, such structures may lose these properties within a realistic \acrshort{hfem}. Multiple instances are reported in the Earth-Moon system where no suitable analog is located within the \acrshort{hfem} for a specific \acrshort{cr3bp} \acrshort{po}, consistent with the existence gaps identified in the current work. For instance, a subset of the L$_{1,2}$ halos does not admit bounded geometries within the \acrshort{hfem} \cite{davis2017stationkeeping, singh2026isolating}; the L$_2$ portion of that behavior is consistent with the resonance mechanism in Sec.~\ref{sec:halo}. Analogs for the ``cycler'' orbits \cite{gomez2023cycler} that link the L$_1$ and L$_2$ regimes are likewise often difficult to construct within the \acrshort{hfem}. Changes in stability are reported in a similar context; \citet{bezrouk2017long} examine the long-term behavior of the \acrshort{dros} under realistic perturbations and report a transition from stable (\acrshort{cr3bp}) to unstable (\acrshort{hfem}) behavior. \citet{liu2024stability} as well as \citet{liu2026frequency} survey the loss of stability in the vicinity of L$_4$ within the \acrshort{hfem}. \citet{almanza2026osculating} also report larger long-term variations near commensurabilities with the ephemeris frequencies for L$_1$ Lyapunov orbits within the \acrshort{hfem}.

In light of the structural changes that may exist in the process of transitioning from the \acrshort{cr3bp} \acrshort{pos} to the \acrshort{hfem} analogs, the normal-internal resonance mechanism supplies two practical capabilities for trajectory design and analysis within the context of spaceflight, beyond its dynamical interest. The first is its interpretive capability. The potential destruction of \acrshort{pos} and the accompanying stability changes within the \acrshort{hfem} may be interpreted through the resonance-induced behaviors of Eq.~\eqref{eq:resonance}, i.e., existence gaps through fold bifurcations ($l = 1$) as well as stability gaps from period-doubling bifurcations ($l = 2$). As the transition between the models from the \acrshort{cr3bp} to the \acrshort{hfem} often relies on a numerical differential corrections process, e.g., \cite{davis2017stationkeeping, sanaga2025unified, sanaga2026systematic}, the underlying reasons for any undesired structural change generally remain obscured within the numerics alone. The normal-internal resonance identifies where the transition may fail to preserve the desired characteristics of the original \acrshort{cr3bp} solutions. The second is its predictive capability. The resonance condition may be evaluated with the information available within the \acrshort{cr3bp} (e.g., the star marker within Fig.~\ref{fig:dro_fold_11}), as the perturbing frequencies are predetermined from the motion of the celestial bodies. In the Earth-Moon system, for example, these frequencies include the anomalistic, synodic, and draconic frequencies that are fixed a~priori. As such, the normal-internal resonance ratios, rendered as curves similar to those in Fig.~\ref{fig:halo_resonance_overlay}, may serve as a preliminary screen to identify \acrshort{cr3bp} \acrshort{pos} that are less susceptible to resonance gaps and, thus, more robustly persist within the \acrshort{hfem}.

\subsection{Limitations and Future Work}
\label{sec:limitations}

The current treatment locates the resonance gaps through numerical continuations but stops short of a quantitative normal form. Thus, several elements of the observed gaps are left empirical, including the opening directions of the one-sided wedges for $l = 1$ (Secs.~\ref{sec:dro_fold_11} and~\ref{sec:dro_higher}) as well as the coefficients in the power law of the gaps, Eqs.~\eqref{eq:fold_scaling}-\eqref{eq:pd_scaling}. Furnishing a normal form is a natural extension to the current analysis that supplies a semi-analytical approximation for the width and direction of the resonance gaps at different ratios; the local normal forms around periodic orbits by \citet{langford2025local, langford2026integrable} and the normal forms of the spin-orbit secondary resonances \cite{gkolias2016theory, gkolias2019accurate} offer concrete examples.

Several questions remain regarding the phase space beyond an existence gap ($l = 1$). The absence of a continuous branch does not by itself establish the absence of a \acrshort{po} altogether; the secondary branch survives beyond the fold (Fig.~\ref{fig:fold_bifurcation}), and additional counterparts may persist through a broken bifurcation, a possibility the current exploration cannot entirely rule out. Grid searches in Secs.~\ref{sec:dro_phase_11} and~\ref{sec:halo_phase} indicate that bounded trajectories are strongly depleted within the existence gap, suggesting the loss of the Lagrangian tori, or at least their confinement to a very narrow region (undetected by the grid resolution and the assumed symmetric configuration). If the \acrshort{po} structures are destroyed outright, the characteristics of the surviving phase space become the pertinent question. The grid searches point to transport-dominated behavior in Secs.~\ref{sec:dro_phase_11} and~\ref{sec:halo_phase}; the origin of this transport as well as its applicability to transfer design remain open.

Finally, the analysis is scoped to (i) the \acrshort{dro} and halo families, (ii) the perturbation supplied by the \acrshort{er3bp}, and (iii) $l \leq 2$ in Eq.~\eqref{eq:resonance}. Any generalization of these restrictions warrants further investigation. Numerous other \acrshort{cr3bp} structures remain to be examined under the normal-internal resonance framework. Likewise, the resonance gaps in the \acrshort{bcr4bp}, \acrshort{qbcp}, and other periodic extensions of the \acrshort{cr3bp} are left to future work. The higher-order resonances ($l \geq 3$) that open no existence or stability gap \cite{broer2003normal} are not investigated here, although they still reorganize the neighboring phase space into island chains whose relevance to spaceflight may warrant a dedicated study.

\section{Concluding Remarks}
\label{sec:conclusions}

The current analysis examines the evolution of \acrshort{cr3bp} \acrshort{pos} into their counterparts within the \acrshort{er3bp}, a periodically forced extension of the \acrshort{cr3bp} where the forcing amplitude corresponds to the eccentricity ($e$) of the primaries. As each family member is continued from the \acrshort{cr3bp} ($e = 0$) toward the Earth-Moon value ($e = 0.055$), a structural change is traced to a normal-internal resonance: a commensurability $l\nu_C = m\nu_P + k\nu_E$ among the center-mode frequency $\nu_C$, the orbital frequency $\nu_P$, and the forcing frequency $\nu_E$. The order $l$ fixes the bifurcation that the resonant member undergoes: either a fold bifurcation ($l = 1$) or a period-doubling bifurcation ($l=2$). Each bifurcation is encountered not by a single orbit but by an interval of neighboring family members, thereby opening a resonance gap in the (period, eccentricity) space. The \acrshort{dro} family supplies the verification, demonstrating fold bifurcations at $(l,m,k) = (1,0,1)$, $(1,0,2)$, and $(1,0,3)$, as well as period-doubling bifurcations at $(2,2,-1)$; grid searches further demonstrate a strong depletion of bounded motion surrounding the resonance ratios. The normal-internal resonance is also consistent with the previously documented Earth-Moon L$_2$ halo existence gaps, where two center modes open two independent resonance channels. The resonance mechanism rests on two ingredients alone: a center eigenvalue pair in the unperturbed \acrshort{cr3bp} monodromy matrix and a forcing frequency from the perturbation. As neither ingredient is particular to the \acrshort{dro} or halo families, nor to the eccentricity of the Earth-Moon primaries, the normal-internal resonance is anticipated to organize the structural evolution of a broad range of \acrshort{cr3bp} solutions along the transition toward a higher-fidelity dynamics model.

\section*{Acknowledgments}
Dr. Beom Park acknowledges financial support from the School of Aeronautics and Astronautics at Purdue University through the Apollo 11 Postdoctoral Fellowship program. The authors also appreciate the valuable discussions with the members of the Multi-Body Dynamics Research Group at Purdue University, including Andrew Langford, Juan-Pablo Almanza-Soto, Jay Singh, and Dale Williams.

\bibliographystyle{unsrtnatinitials}
\bibliography{references}

\clearpage

\end{document}